\documentclass[11pt,a4paper]{article}
\usepackage[T1]{fontenc}
\usepackage{lmodern}
\usepackage{amsmath,amssymb,amsthm}
\usepackage[hmargin=26mm,vmargin=24mm,headheight=15pt]{geometry}
\usepackage{microtype}
\usepackage{xcolor}
\definecolor{ink}{RGB}{23,64,96}
\usepackage[colorlinks=true,linkcolor=ink,citecolor=ink,urlcolor=ink,
pdftitle={Optimal logarithmic stability and finite measurements in phaseless inverse medium scattering},
pdfauthor={Yanbo Wang and Dan Liao}]{hyperref}
\newtheorem{theorem}{Theorem}[section]
\newtheorem{lemma}[theorem]{Lemma}
\newtheorem{corollary}[theorem]{Corollary}
\theoremstyle{remark}

\numberwithin{equation}{section}
\newcommand{\R}{\mathbb R}
\newcommand{\C}{\mathbb C}
\newcommand{\Z}{\mathbb Z}
\newcommand{\T}{\mathbb T}
\newcommand{\K}{\mathcal K}
\newcommand{\M}{\mathcal M}
\newcommand{\D}{\mathcal D}
\newcommand{\eps}{\varepsilon}
\newcommand{\dd}{\,\mathrm d}
\newcommand{\ii}{\mathrm i}
\newcommand{\norm}[1]{\left\|#1\right\|}
\newcommand{\av}[1]{\langle #1\rangle}
\DeclareMathOperator{\supp}{supp}
\DeclareMathOperator{\re}{Re}
\DeclareMathOperator{\im}{Im}
\newcommand{\arx}[1]{\href{https://arxiv.org/abs/#1}{arXiv:#1}}
\allowdisplaybreaks[2]
\DeclareMathOperator{\sym}{sym}
\DeclareMathOperator{\tr}{tr}
\newcommand{\Us}{\mathsf{U}}
\newcommand{\Ss}{\mathsf{S}}
\newcommand{\ccf}{\mathbf c}
\newcommand{\Ac}{\mathsf{A}}
\newcommand{\Dc}{\mathsf{D}}
\title{\bfseries\Large Optimal logarithmic stability and finite\\[3pt]
measurements in phaseless inverse medium scattering}
\author{Yanbo Wang\thanks{Independent researcher, Shanghai, China. \texttt{ybwang@fudan.edu.cn}}\quad Dan Liao\thanks{Lightupsoft Pty Ltd., Adelaide 5085, Australia. \texttt{liaodan@gmail.com}}}
\date{}
\begin{document}
\maketitle
\vspace{-2.6em}
\begin{abstract}
This paper is concerned with the recovery of a real potential in three
dimensions from the modulus of the total field at a single frequency,
where a point source and a receiver move independently on a connected
closed real analytic surface. The potentials lie in a fixed ball of
$H^s$ with an integer $s\ge2$, and are supported in a fixed compact set
with nonempty interior inside the surface. A logarithmic stability estimate is established
for the $H^t$ error, $0\le t<s$, in terms of the $L^2$ error of the
modulus on a set of pairs of positive measure. The logarithm enters
with the exponent $s-t$, which cannot be improved even if the phase is
measured. For root-mean-square noise at most $\varepsilon$, we take
the infimum of the worst-case $H^t$ error over reconstruction maps
and over all lists, chosen in advance, of $m$ pairs of distinct points. The upper bounds stated below are obtained with $m$ different pairs from the given set of pairs. With $L=\log(1/\varepsilon)$
and $m=\lceil L^\rho\rceil$ with fixed $\rho>0$, the infimum is $L^{-(s-t)\min\{1,\rho/4\}}$ as $\varepsilon\to0$, up to a power of $\log L$.
For the first variation of the
modulus of the total field at the zero potential, with directions in
the same class and the same noise, the exponent is $(s-t)\min\{1,\rho/3\}$.
The least number of pairs chosen in advance that suffices to reach the full-data rate $L^{-(s-t)}$ up to a constant factor
is of order $L^4$, up to a power of $\log L$, in the nonlinear problem,
and of order $L^3$ after linearization.
\end{abstract}

\section{Introduction}\label{sec:intro}

We consider the recovery of a real, compactly supported potential in
$\R^3$ from phaseless data at a single frequency. A point source at
$y$ generates a field and a receiver at $x$ records its modulus, where
$x$ and $y$ range independently over a closed surface enclosing the
support of the potential.

Let $\Gamma\subset\R^3$ be a compact, connected, embedded real
analytic surface without boundary. Denote the bounded
component of its complement by $\Omega_{\rm int}$. Fix a wavenumber $k>0$, a bound $M>0$, an integer
$s\ge2$ and a compact set $K_*\subset\Omega_{\rm int}$, whose interior is
nonempty as the lower bounds require. We define the class of potentials
\begin{equation}\label{eq:class}
 \K=\{q\in H^s(\R^3;\R):\ \supp q\subset K_*,
                         \ \norm{q}_{H^s(\R^3)}\le M\}.
\end{equation}
For $\alpha\ge0$ put $\norm
v_{H^\alpha}=\norm{(1+|\xi|^2)^{\alpha/2}\widehat v(\xi)}_{L^2_\xi}$ on $\R^3$,
with the unitary Fourier transform.

For $x,y\in\R^3$ with $x\ne y$ let $\Phi(x,y)=e^{\ii k|x-y|}/(4\pi|x-y|)$ be the outgoing
fundamental solution of the Helmholtz equation, and write
$S=\{x\in\R^3:|x|=1\}$. For $q\in\K$ and
$y\in\R^3\setminus K_*$, let the total field $G_q(\cdot,y)$ be the
solution of
\begin{equation}\label{eq:green}
 (\Delta_x+k^2+q(x))G_q(x,y)=-\delta_y(x),\qquad
 \lim_{r\to\infty}r(\partial_r-\ii k)G_q(r\omega,y)=0,
\end{equation}
where the limit is uniform in $\omega\in S$ and $W_q(\cdot,y)\in H^2_{\rm loc}(\R^3)$
for the scattered field $W_q=G_q-\Phi$.
This solution exists and is unique, and
$W_q$ is bounded on $\Gamma^2$, as proved in Lemma~\ref{lem:analytic}(a),(b).

Let $\D=\{(x,x):x\in\Gamma\}$ and let $U\subset \Gamma^2\setminus\D$
be measurable with product surface measure $|U|>0$, used in
$L^2(U)$. The set $U$ need not contain an open set in
$\Gamma^2$. Define the data maps
\begin{equation}\label{eq:data}
 \M_U(q)=(|G_q|-|\Phi|)|_U,\qquad
 \mathcal C_U(q)=W_q|_U\qquad(q\in\K).
\end{equation}
We subtract the known modulus $|\Phi|$ because it is not square
integrable near $\D$, whereas $\big||G_q(x,y)|-|\Phi(x,y)|\big|\le |W_q(x,y)|$. The
inverse problem is to recover $q$ from the phaseless data $\M_U(q)$.
The map $\mathcal C_U$ gives the corresponding data with phase and is
used for comparison.

\subsection{Related work}

Novikov \cite[Theorem~2.3]{Nov} showed that phaseless point-source
data on an open set of pairs of exterior points determine the
potential. Such a set is six-dimensional, whereas $\Gamma^2$ is
four-dimensional. In other measurement geometries, uniqueness was also proved from phaseless data on an
interval of frequencies \cite{Kli} and, at a fixed frequency, from the
moduli of the fields of single point sources and of superpositions of
two point sources \cite{XZZ,ZSGL}.

For data with phase, logarithmic stability was proved by Stefanov
\cite{Ste} for scattering at fixed energy, locally near a given
potential, and by H\"ahner and Hohage
\cite{HH} for near-field data.
For $H^s$ contrasts and the error in $H^t$ with $3/2<t<s$ and
$s\ne2t+3/2$, the estimate in \cite[Corollary~2.3]{HW}, under the
hypotheses of that corollary, gives a logarithmic exponent of at most $1$, compared with $s-t$ in Theorem~\ref{th:upper}. For the Dirichlet-to-Neumann map,
Novikov \cite[Theorem~2.2]{NovGC} states an $L^\infty$ stability
estimate with exponent $\varkappa-d$ for $W^{\varkappa,1}$ potentials in dimension $d\ge3$, $\varkappa>d$,
under a spectral condition. For
near-field data in $L^2$ and the $L^\infty$ error the exponent for such potentials is $(\varkappa-d)/d$ for $d\ge3$ in
\cite[Theorem~2.1]{IsaNear} and $(\varkappa-3)/3$ for $d=3$ in
\cite[Theorem~1.1]{IN}, and the authors of \cite[Remark~2.1]{IsaNear} and \cite[Section~1]{IN} suggested that
the exponents $\varkappa-d$ and $\varkappa-3$ can be reached. Here $\varkappa-d$ plays the role of $s-t$, since $W^{\varkappa-d,\infty}$ has the same Sobolev index as $W^{\varkappa,1}$.

Conversely, Mandache \cite[Theorem~2]{Man} constructed complex
potentials whose Dirichlet-to-Neumann maps are exponentially close to
that of the zero potential. For real potentials, exponential
instability on energy intervals free of Dirichlet eigenvalues is proved in \cite[Theorem~2.3]{IsaInst}. At fixed energy, Isaev
\cite[Remark~2.1]{IsaFar} excluded exponents larger than $5\varkappa/3$ for
real potentials in $C^\varkappa$ with the $L^\infty$ error and the scattering
amplitude as data. Entropy arguments for instability are given in \cite{KRS}.

Finitely many measurements were considered for finite-dimensional
classes with Lipschitz stability in \cite{AS22}, including inverse
scattering, for random measurements in \cite{APSS,ASS26}, and for
linear maps sampled with bounded noise in \cite[Corollary~17]{ADGG}.
For the Calder\'on problem in dimension $d\ge2$, linearized at a constant conductivity as a
map from $L^2$ of an interior set to Hilbert--Schmidt operators,
\cite[Theorem~1]{SJ26} gives order $(\log(1/\eps))^d$ singular values
above $\eps$ as $\eps\downarrow0$. Under the hypotheses of \cite[Theorem~1.1]{AAFS}, projecting the
Neumann-to-Dirichlet map onto the first $n_{\rm S}$ Steklov modes on each side
preserves Lipschitz stability up to a factor of two if
$n_{\rm S}\ge C(\log C_{\rm Lip})^{d-1}$ with a constant $C$, where $C_{\rm Lip}$ is the full-data
Lipschitz constant. For $d=3$ the number $n_{\rm S}^2$ of matrix entries can thus
be of order $(\log C_{\rm Lip})^4$. The powers $3$ and $4$ appear in Corollary~\ref{cor:born}.

The results above do not give the optimal exponent for phaseless data on a surface,
or the least number of pairs chosen in advance for which noisy point values give, up to a constant
factor, the accuracy of noisy data on $U$. We determine both. For noise of size
$\eps$ this number is of order $[\log(1/\eps)]^4$, up to a power of $\log\log(1/\eps)$, and of
order $[\log(1/\eps)]^3$ after linearization.

\subsection{Main results}\label{sec:model}
Unless otherwise stated, constants may change from line to line and depend only on $\Gamma,K_*,k,M,s$ and a
positive lower bound for $|U|$, and those with the subscript $t$
also on $t$. For $q_1,q_2\in\K$ write
\begin{equation}\label{eq:errors}
 \delta=\norm{|G_1|-|G_2|}_{L^2(U)} ,\qquad G_j=G_{q_j}\quad(j=1,2).
\end{equation}
Our main results are Theorems~\ref{th:upper}, \ref{th:lower} and~\ref{th:rate}.

\begin{theorem}\label{th:upper}\label{th:unique}
For each $0\le t<s$ there is $C_t>0$ such that for all
$q_1,q_2\in\K$, with $\delta$ as in \eqref{eq:errors},
\begin{equation}\label{eq:up}
 \norm{q_1-q_2}_{H^t}\le C_t
          \big[\log(3+\delta^{-1})\big]^{-(s-t)} ,
\end{equation}
where $[\log(3+\delta^{-1})]^{-(s-t)}=0$ for $\delta=0$.
In particular, if $|G_1(x,y)|=|G_2(x,y)|$ for almost every $(x,y)\in U$, then
$q_1=q_2$.
\end{theorem}

Since $K_*$ and $M$ are arbitrary and $s=2$ is allowed, the last
statement applies to every real potential in $H^2(\R^3)$ with compact
support in $\Omega_{\rm int}$.

For
either data map $\mathcal A$ in \eqref{eq:data}, define the modulus of
continuity of the inverse of $\mathcal A$ on $\K$ by
\begin{equation}\label{eq:mod}
 \omega_t^{\mathcal A}(\eps)=
 \sup\left\{\norm{q_1-q_2}_{H^t}: q_1,q_2\in\K,\
   \norm{\mathcal A(q_1)-\mathcal A(q_2)}_{L^2(U)}\le\eps\right\}\quad(0\le t<s,\ \eps\ge0).
\end{equation}

\begin{theorem}\label{th:lower}\label{cor:mod}
There exist $c,C,b>0$ and potentials $q_N^\pm\in\K$, $N=1,2,\dots$,
such that
\begin{align}
 \norm{q_N^+-q_N^-}_{H^t}&\ge c N^{t-s},\quad 0\le t\le s,
                 \label{eq:lo1}\\
 \norm{W_{q_N^+}-W_{q_N^-}}_{L^\infty(\Gamma^2)}
           &\le C e^{-bN}.\label{eq:lo2}
\end{align}
Moreover, for either data map $\mathcal A$ and each $0\le t<s$,
there are $c_t,C_t>0$ and $\eps_0\in(0,1)$ with
\begin{equation}\label{eq:sharp}
 c_t[\log(1/\eps)]^{-(s-t)}
 \le\omega_t^{\mathcal A}(\eps)
 \le C_t[\log(1/\eps)]^{-(s-t)}
 \quad (0<\eps<\eps_0).
\end{equation}
\end{theorem}

Since \eqref{eq:sharp} holds for $\mathcal C_U$, measuring the phase does not improve the exponent $s-t$. The
worst-case error of the best reconstruction from data on $U$ with
$L^2$ noise of size $\eps$ is also of order $[\log(1/\eps)]^{-(s-t)}$ as $\eps\downarrow0$, as proved in Corollary~\ref{cor:minimax}.

We now turn to finitely many pairs chosen in advance. For an
integer $m\ge1$ let $Z=(z_i)_{i=1}^m$ be a list of length $\#Z=m$ of pairs
$z_i\in\Gamma^2\setminus\D$, which need not be distinct or belong to
$U$. For a data map $\mathcal A$ and $q\in\K$, let $\mathcal A_Z(q)\in\mathbb F^m$
have the entries $|G_q(z_i)|-|\Phi(z_i)|$,
with $\mathbb F=\R$, if $\mathcal A=\M_U$, and $W_q(z_i)$, with
$\mathbb F=\C$, if $\mathcal A=\mathcal C_U$. This vector does not
involve $U$. Let
$\norm{e}_m=(m^{-1}\sum_{i=1}^m|e_i|^2)^{1/2}$ for $e\in\mathbb F^m$.
For $0\le t<s$ and $\eps\ge0$, define the worst-case error of the best
reconstruction from the list $Z$ by
\[
 \mathfrak R_t(Z,\eps)=
 \inf_{\mathcal R:\mathbb F^m\to H^t(\R^3;\R)}
 \sup_{q\in\K,\ \norm e_m\le\eps}
 \norm{\mathcal R(\mathcal A_Z(q)+e)-q}_{H^t},
\]
where the infimum is over all maps $\mathcal R$. Let
$R_t(m,\eps)=\inf_{\# Z=m}\mathfrak R_t(Z,\eps)$. We omit $\mathcal A$ from both symbols. Put $L=\log(1/\eps)$, with $L=\infty$ and
$L^{-a}=0$ for $\eps=0$, $a>0$.

\begin{theorem}\label{th:rate}
Let $0\le t<s$. There exist constants $c_t,C_t>0$ and $L_t>1$,
depending only on $\Gamma,K_*,k,M,s,t$ and, in the case of $C_t$, on
a positive lower bound for $|U|$, such that for either data map, all
$m\ge1$ and all $\eps>0$ with $L\ge L_t$,
\[
 c_t\max\{L^{-(s-t)},m^{-(s-t)/3},[m^{1/4}(\log L)^2]^{-(s-t)}\}
 \le R_t(m,\eps)\le C_t\max\{L^{-(s-t)},m^{-(s-t)/4}\}.
\]
For each $m\ge1$ there is a list $Z$ of $m$ distinct pairs in $U$,
independent of $\eps$, such that the upper bound holds for
$\mathfrak R_t(Z,\eps)$ for both data maps and all such $\eps$.
\end{theorem}

For fixed $m$ and small $\eps$ the second term of the lower bound is the largest.
Let $L\ge L_t$. If $R_t(m,\eps)\le AL^{-(s-t)}$ for a fixed $A>0$, the third
term, proved in Section~\ref{ss:finish}, gives
\begin{equation}\label{eq:necessary}
 m\ge (c_t/A)^{4/(s-t)}L^4/(\log L)^8 .
\end{equation}
For $m=\lceil L^\rho\rceil$ with fixed $\rho>0$ the
bounds in Theorem~\ref{th:rate} are of order $L^{-(s-t)\min\{1,\rho/4\}}$ up to the factor
$(\log L)^{2(s-t)}$ as $L\to\infty$.

For $0\le t<s$ let $\dot R_t(m,\eps)$ be the analogue of $R_t(m,\eps)$
for the first variations $\dot W[q]$ and $\dot M[q]$ of $W_q$ and $|G_q|-|\Phi|$ at zero in
directions $q\in\K$, given in \eqref{eq:born}, with the same noise model.
We prove in Theorem~\ref{th:born} that, for both linearized maps and all $m,L\ge1$,
\begin{equation}\label{eq:linrate}
 c_t\max\{L^{-(s-t)},m^{-(s-t)/3}\}
 \le\dot R_t(m,\eps)\le C_t\max\{L^{-(s-t)},m^{-(s-t)/3}\}.
\end{equation}
Both linearizations are injective on $\K$, and for data on all of $U$ their rate is again
$L^{-(s-t)}$. For $\eps>0$, $L\ge L_t$ and $m=\lceil L^3\rceil$ the error $\dot R_t(m,\eps)$ is also of this order,
while by the third lower bound in Theorem~\ref{th:rate} the nonlinear error is at least
$c_tL^{-3(s-t)/4}(\log L)^{-2(s-t)}$.

To prove Theorem~\ref{th:upper} we start on a positive-measure subset of $U$ away from the diagonal
and propagate the bound for $|G_1|^2-|G_2|^2$ to pairs near the diagonal. For such pairs
the product $|x-y|(|G_1|^2-|G_2|^2)$ equals $A+|x-y|B$ with analytic $A$, a multiple of $\re(W_{q_1}-W_{q_2})$, and analytic $B$, which contains
$(\im G_1)^2-(\im G_2)^2$. Along a regular real analytic curve through $y$ in $\Gamma$, the analytic continuation of $|x-y|$
from one side changes sign across $y$, allowing us to separate $A$ and $B$.
By \eqref{eq:flux} and Lemma~\ref{lem:sign} the continuous extension of $\im G_q$ to
the diagonal is positive, so the bounds for $A$ and $B$ give one for $\im(W_{q_1}-W_{q_2})$ near the diagonal.
By analyticity the bound for $W_{q_1}-W_{q_2}$ propagates to $\Gamma^2$. Complex geometrical optics
solutions $e^{\ii\zeta\cdot x}(1+r_\zeta(x))$, $\zeta\in\C^3$, \cite{Fad,SU}, constructed as in \cite[Section~2]{Ha}, test the
Fourier modes of $q_1-q_2$ up to a sufficiently large frequency $T$, as in \cite[Lemma~3.3]{HH} and
\cite[Lemma~3.3]{HW}. For large $T$ the squared Fourier errors from the remainders in products of two such solutions sum to at most
$CT^{-2}\norm{q_1-q_2}_{L^2}^2$ for any number of modes, since
$r_\zeta=O(T^{-1})$ in $H^2$ and $\sum_{m\in\Z^3}(1+|m|^2)^{-2}<\infty$ (\eqref{eq:cgoest} and Lemma~\ref{lem:sum}). The propagated error contributes at most $Ce^{C_1T}\delta^\theta$
for some $C_1,\theta>0$, so we can take $T=\theta\log(1/\delta)/(2C_1)$ for small $\delta>0$.
Pairs $\pm q$ of real potentials oscillating in the azimuthal angle, adapted from
\cite{Man}, give the matching lower bound.

The upper bounds in Theorems~\ref{th:rate} and~\ref{th:born} use pairs chosen by nearly
maximizing Gram determinants, so that the values at these pairs bound the functions in a
finite-dimensional space. This space consists of polynomials in the four
coordinates of a pair in Theorem~\ref{th:rate} and comes from moments in
the three variables of the potential in Theorem~\ref{th:born}, hence the factors $1/4$ and $1/3$ in the exponents of $m$.
A three-dimensional bump construction gives the
lower bound $c_tm^{-(s-t)/3}$ in both theorems. A dimension count suggests why nonlinear data
need more pairs than linearized data. For small potentials supported in a fixed small ball, the scattered field on
$\Gamma^2$ is given, up to an error exponentially small in $l\ge1$, by a symmetric matrix indexed
by the $(l+1)^2$ harmonics through degree $l$, see \eqref{eq:physical-end}. Such matrices form a
space of dimension of order $l^4$, while the values at $m$ pairs impose at most $2m$ real
linear conditions on them. For every integer $p\ge1$ the linearized fields lie
within $O(2^{-p})$ of a space of dimension $O(p^3)$ (Lemma~\ref{lem:born-rank}). The matrix count
does not show which matrices come from potentials. For the lower bound with $m^{1/4}$ in
Theorem~\ref{th:rate} we surround an oscillating core potential by a fixed outer shell and an
inner shell. We join the core potential to its negative by a path of operators.
Along this path we adjust the inner shell potential to keep the $2m$
real matrix measurements nearly constant
(Appendices~\ref{sec:setup} and~\ref{sec:necessity}).
At the endpoints this gives two potentials with nearly identical data.
In our construction each shell contributes a factor $\log L$ to the
frequency scale, accounting for $(\log L)^2$ in the lower bound.

In Section~\ref{sec:phase} we recover the scattered field
on $\Gamma^2$ from the modulus on $U$, and in Sections~\ref{sec:cgo} and~\ref{sec:lower} we prove
Theorems~\ref{th:upper} and~\ref{th:lower}. Section~\ref{sec:samples} treats noisy data
on $U$ and part of Theorem~\ref{th:rate}, and Section~\ref{sec:born} the linearized
problem. Section~\ref{ss:finish} completes the proof of Theorem~\ref{th:rate} by
a matrix estimate from Appendices~\ref{sec:setup} and~\ref{sec:necessity}.
Appendix~\ref{app:flux} proves the bilinear estimate in Lemma~\ref{lem:pair}.

\section{Recovery of the scattered field}\label{sec:phase}
Let $G_j$ and $\delta$ be as in \eqref{eq:errors} and put $W_j=W_{q_j}$.
Theorem~\ref{th:upper} is based on the following lemma.
\begin{lemma}\label{th:phase}
There exist $C>0$ and $0<\theta<1$ such that for every $q_1,q_2\in\K$,
\begin{equation}\label{eq:phase}
 \norm{W_1-W_2}_{L^\infty(\Gamma^2)}\le C\delta^\theta.
\end{equation}
\end{lemma}

\subsection{Analytic dependence of \texorpdfstring{$W_q$}{Wq} on \texorpdfstring{$x$ and $y$}{x and y}}

Let $\mathcal O$ be a bounded open set containing $K_*$ compactly, and let
$\mathcal E\subset\R^3\setminus\overline{\mathcal O}$ be compact. The points $x,y$ vary on $\mathcal E$, which is
$\Gamma$ for the measurements, with $\mathcal O\Subset\Omega_{\rm int}$, and contains rotated copies of $\Gamma$ in Lemma~\ref{lem:rotation}.
For complex $x,y$ with $\re((x-y)\cdot(x-y))>0$ we take $|x-y|=((x-y)\cdot(x-y))^{1/2}$ in $\Phi(x,y)$, with the bilinear product
and the principal root. In all other places $|z|$ is the Euclidean norm of $z\in\C^3$. For $\eta>0$ write
$\mathcal E_\eta=\{z\in\C^3:\operatorname{dist}(z,\mathcal E)<\eta\}$.

\begin{lemma}\label{lem:analytic}
(a) For each $q\in\K$, \eqref{eq:green} has a unique solution for $y\in \mathcal E$.
(b) There exist $\eta,C>0$, depending on
$\mathcal O$ and $\mathcal E$ but not on $q$, such that
$W_q$ extends holomorphically to $\mathcal E_\eta\times \mathcal E_\eta$ with modulus
at most $C$. (c) The extension depends continuously on $q$ in the
supremum norm when $\K$ is given the $C^0$ topology.
(d) $G_q(x,y)=G_q(y,x)$ for distinct $x,y\in\mathcal E$.
\end{lemma}
The proof uses $K_*$ only through $\supp q\subset K_*$, so any compact
subset of $\mathcal O$ containing the supports may replace it.
Let $V$ be the integral operator on $L^2(\mathcal O)$ with kernel $\Phi$, let
$Q$ denote multiplication by $q\in\K$, and put $\phi_y=\Phi(\cdot,y)$ on $\mathcal O$ for $y\in\mathcal E_\eta$ with $0<2\eta<\operatorname{dist}(\mathcal E,\mathcal O)$.

\begin{proof}
For uniqueness, let $v$ be an outgoing homogeneous solution, which is in
$H^2_{\rm loc}$ by
elliptic regularity. Since $q$ is real, $\im\int_{|x|=r}\overline v\,\partial_rv\dd S=0$ for large $r$.
As $r\to\infty$ this tends to $k\int_S|v^\infty|^2\dd S$,
where $v(r\omega)=e^{\ii kr}v^\infty(\omega)/r+O(r^{-2})$ for $\omega\in S$.
Hence $v^\infty=0$ and $\int_{|x|=r}|v|^2\dd S=O(r^{-2})$. By Rellich's lemma \cite[Lemma 2.12]{CK}, $v$
vanishes outside a ball.
To show that $v=0$, set $w=e^{-\tau x_1}v$ for $\tau>0$. In
$(\Delta+\tau^2+k^2)w+2\tau\partial_1w=-qw$ the two terms on
the left are orthogonal for the real inner product by integration
by parts. Thus $2\tau\norm{\partial_1 w}_2\le\norm q_\infty\norm w_2$.
Poincar\'e's inequality $\norm w_2\le C\norm{\partial_1w}_2$ on a slab
containing $\supp v$ gives $v=0$ for large $\tau$.

For existence, note that the kernel of $V$ is square integrable, so $VQ$ is compact. Any $v\in L^2(\mathcal O)$ with $v=VQv$ extends by
the same formula to an outgoing homogeneous solution, so $v=0$. Hence
$I-VQ$ is invertible by Fredholm theory. The inverses are uniformly
bounded and continuous in $q$ since $\K$ is compact in $C^0$ by
compact Sobolev embedding on a ball containing $K_*$ and weak $H^s$ compactness.
For $x\in\R^3$ and $y\in\mathcal E$ set
\begin{equation}\label{eq:vol}
 W_q(x,y)=\int_{\mathcal O}\Phi(x,z)
           [Q(I-VQ)^{-1}\phi_y](z)\dd z .
\end{equation}
Adding $\Phi$ to \eqref{eq:vol} gives $(I-VQ)^{-1}\phi_y$ on $\mathcal O$, hence the
required solution everywhere by applying $\Delta+k^2$.
For $x\in\mathcal E_\eta$, $z\in\mathcal O$, we have
$\re((x-z)\cdot(x-z))\ge(\operatorname{dist}(\mathcal E,\mathcal O)-\eta)^2-\eta^2>0$
by the choice of $\eta$. This gives bounded holomorphic
$L^2$-valued kernels in both $x$ and $y$. Now (b) and (c) follow by bilinearity of \eqref{eq:vol}
and (d) by the transpose identity $(I-QV)^{-1}Q=Q(I-VQ)^{-1}$.
\end{proof}

For $x,y\in \Gamma$ put $r=|x-y|$ and define, with $\sin(kr)/r=k$ for $r=0$,
\begin{equation}\label{eq:ab}
 a_q(x,y)=\re W_q(x,y),\qquad
 b_q(x,y)=\frac{\sin(kr)}{4\pi r}+\im W_q(x,y).
\end{equation}
Thus $b_q(x,y)=\im G_q(x,y)$ for $x\ne y$. Both $a_q$ and $b_q$ have uniformly bounded holomorphic extensions near $\Gamma^2$:
the quotient is entire in $r^2$, and $W_q$ and
$\overline{W_q(\bar x,\bar y)}$ extend by Lemma~\ref{lem:analytic}(b). Let $\Omega_{\rm ext}$ be the unbounded component of $\R^3\setminus\Gamma$.
\begin{lemma}\label{lem:sign}
There is a constant $c_0>0$ such that $b_q(y,y)\ge c_0$ for all
$y\in \Gamma$ and $q\in\K$.
\end{lemma}

\begin{proof}
We apply Green's identity to $G=G_q(\cdot,y)$ on a large ball minus
$\{|x-y|\le\epsilon\}$ with small $\epsilon>0$. For $|x-y|=\epsilon$ we have
$G(x)=(4\pi\epsilon)^{-1}+a_q(y,y)+\ii b_q(y,y)+O(\epsilon)$ and
$\partial_\nu G(x)=(4\pi\epsilon^2)^{-1}+O(1)$ with inward radial normal $\nu$.
Thus $\im\int_{|x-y|=\epsilon}\overline G\,\partial_\nu G\dd S\to-b_q(y,y)$ as $\epsilon\downarrow0$, giving
\begin{equation}\label{eq:flux}
 b_q(y,y)=k\int_S|G_q^\infty(\omega,y)|^2\dd S_\omega ,
\end{equation}
where $G(r\omega)=e^{\ii kr}G_q^\infty(\omega,y)/r+O(r^{-2})$ as $r\to\infty$.
If the integral vanished, Rellich's lemma and analytic continuation
would give $G=0$ in the connected set $\Omega_{\rm ext}$, which is
disjoint from $K_*$. This contradicts $|G(x)|\to\infty$ as $x\to y$ with
$x\in\Omega_{\rm ext}$. Strict positivity is uniform by
Lemma~\ref{lem:analytic}(b),(c) and compactness of $\K\times \Gamma$.
\end{proof}

\subsection{Propagation of \texorpdfstring{$|G_1|^2-|G_2|^2$}{the difference} from a measurable set}

The next two lemmas are used for phase recovery, the first also in the
proofs of Lemmas~\ref{lem:trace} and~\ref{lem:inner}, and the argument of the second in Theorems~\ref{th:rate} and~\ref{th:born}. Write
$J_\rho=\{z\in\C:\operatorname{dist}(z,J)<\rho\}$ for a real interval $J$ and $\rho>0$.
\begin{lemma}\label{lem:prop}
Let $I_0$ be a nondegenerate closed subinterval of the interior of a
compact interval $J$, and let $\rho>0$. There are $C>0$ and
$\beta\in(0,1)$ depending only on $I_0,J,\rho$ such that, for every $M_0>0$, every
holomorphic $f:J_\rho\to\C$ with $|f|\le M_0$ satisfies
\begin{equation}\label{eq:prop}
 \sup_J|f|\le C M_0^{1-\beta}(\sup_{I_0}|f|)^\beta .
\end{equation}
\end{lemma}

\begin{proof}
Let $\omega$ be the harmonic measure of $I_0$ in
$J_\rho\setminus I_0$. It extends continuously to $I_0$ with value $1$ and
has positive minimum $\beta<1$ on $J$. By the maximum principle
for $\log(|f|/M_0)-\omega\log(\sup_{I_0}|f|/M_0)$, \eqref{eq:prop} holds if
$\sup_{I_0}|f|>0$, and otherwise by the identity theorem.
\end{proof}

Put $X=\Gamma^2\setminus\D$, with $\D$ as in Section~\ref{sec:intro}, and $H=|G_1|^2-|G_2|^2$ on $X$.
We call a closed analytic coordinate cube $\mathcal Q\subset X$ small if its surface
densities are bounded above and below and, with $h_Q$ its diameter in coordinates,
$H(z+wv)$ is holomorphic for $z\in\mathcal Q$, real $|v|=1$ and
$|w|\le4h_Q$, with a bound uniform in $q_1,q_2\in\K$.
\begin{lemma}\label{lem:patch}
Let $\mu>0$ and let $E\subset X$ be compact. There are
$C_E,\beta_E>0$ such that $\sup_E |H|\le C_E\delta^{\beta_E}$ for every measurable $U\subset X$
with $|U|\ge\mu$ and all $q_1,q_2\in\K$ with $\delta\le1$.
\end{lemma}

\begin{proof}
\textit{Step 1. Local estimate.}
We prove $|H|\le C\delta^\beta$ on one cube for some $\beta>0$, localizing \cite[Theorem~4]{AEWZ}.
Delete a diagonal neighborhood of measure below $\mu/2$ and
cover the remainder by finitely many small cubes, which exist since, by
Lemma~\ref{lem:analytic}(b), $|G_q|^2$ extends as $G_q(x,y)\overline{G_q(\bar x,\bar y)}$.
On some cube $|U\cap\mathcal Q|\ge c$ and
$\norm H_{L^2(U\cap\mathcal Q)}\le C\delta$ as the fields are bounded.
By Chebyshev's inequality $|H|\le C\delta$ on a subset of $U\cap\mathcal Q$ of measure at least $c'>0$.
From any $z\in\mathcal Q$ some ray $z+rv$, $r\ge0$, meets this subset in
length at least a fixed $\ell>0$, by polar integration with Jacobian
bounded by $h_Q^3$. For $p\ge1$ choose $p+1$ nodes in this intersection separated by
$\ell/(4p)$, since each selection excludes at most $\ell/(2p)$.
Interpolating $w\mapsto H(z+wv)$ at these nodes and bounding the remainder at $w=0$ by
Cauchy's formula on $|w|=4h_Q$, we obtain
\[
 |H(z)|\le C\delta(4ph_Q/\ell)^p\sum_{i=0}^p\frac1{i!(p-i)!}
       +C3^{-p-1}\le C(\delta A^p+3^{-p})
\]
for fixed $A>1$, since all nodes lie in $[0,h_Q]$, $\sum_{i=0}^p1/(i!(p-i)!)=2^p/p!$ and $p^p/p!\le e^p$.
With $p=\max\{1,\lfloor\log(1/\delta)/\log(3A)\rfloor\}$ we get
$|H(z)|\le C\delta^{\log3/\log(3A)}$, also for $\delta=0$ by letting
$p\to\infty$.

\textit{Step 2. Propagation.}
To bound $H$ on $E$, we apply this estimate on successive small cubes, with a fixed
open overlap with the preceding one as measured subset. Since $\D$ has
codimension two, $X$ is path connected and finitely many such chains
from each starting cube cover $E$ by compactness.
We take the smallest exponent. Steps~1 and~2 apply to any
family uniformly holomorphic and bounded in the indicated charts,
also on $\Gamma^2$ if the bounds extend across $\D$.
\end{proof}

\subsection{Phase recovery in one surface chart}\label{c:chart}
For nonlinear and linearized data we need the next estimate for functions of the form $A+rB$ with $r=|x-y|$, such as $rH$ in \eqref{eq:H} below. Suppose $A,B$ have bounded holomorphic extensions
near $\Gamma^2$ and $\norm{A+rB}_{L^2(U_0)}\le\eta_0\le1$, where $|U_0|\ge\mu_0>0$ and $U_0$ is in one of the
small cubes covering $X$ away from $\D$ in Lemma~\ref{lem:patch}. Then
\begin{equation}\label{eq:separate}
 \sup_{\Gamma^2}(|A|+|B|)\le C\eta_0^\theta
\end{equation}
for some $\theta>0$. Here $C,\theta$ depend only on $\Gamma$, the complex
neighborhood, the bounds for $A,B$ and $\mu_0$. Indeed, after subdividing cubes if
necessary, the proof of Lemma~\ref{lem:patch} bounds
$A+rB$ on compact subsets of $X$ by a power of $\eta_0$.
To separate $A$ and $B$, take, for small real $u$ and a local analytic parametrization $\chi$, $y=\chi(p)$ and
$x=\chi(p+uv)$ with $p$ in a closed disk in the parameter domain
and $v$ a planar unit vector. To replace $r$ by a holomorphic function of $u$, define
\[
 \sigma(u)=u\sqrt{\Theta(u)\cdot\Theta(u)},\qquad
 \Theta(u)=(x-y)/u,\quad\Theta(0)=d\chi(p)v
\]
with the principal root, since $\Theta(0)\cdot\Theta(0)>0$. Then $\sigma$
is holomorphic near $[-2h,2h]$ for small fixed $h>0$, uniformly
by immersion and compactness, with $r=|\sigma|\asymp|u|$ for real $u$.
Since $r=\pm\sigma$ for $\pm u>0$, a power of $\eta_0$ bounds $A+\sigma B$ on $[h,3h/2]$ and
$A-\sigma B$ on $[-3h/2,-h]$, and by Lemma~\ref{lem:prop} also $A-\sigma B$ on
$[h,3h/2]$, where $\sigma\ge ch$.
Adding and subtracting $A\pm\sigma B$, we bound $A,B$ on an open set of
pairs since $p,u,v$ vary. Step~2 of
Lemma~\ref{lem:patch} then gives \eqref{eq:separate}.

\begin{proof}[Proof of Lemma~\ref{th:phase}]
With $a_j=a_{q_j}$ and $b_j=b_{q_j}$ we have
\begin{equation}\label{eq:H}
 rH=\underbrace{\frac{\cos(kr)}{2\pi}(a_1-a_2)}_{A}
 +r\underbrace{(a_1^2-a_2^2+b_1^2-b_2^2)}_{B}.
\end{equation}
By Step~1 of Lemma~\ref{lem:patch}, \eqref{eq:separate} applies with
$\eta_0=C\delta\le1$. Near $\D$, $\cos(kr)\ge1/2$ and
$b_1+b_2\ge c_0$ uniformly by Lemma~\ref{lem:sign} and Cauchy's
estimates. Hence $|a_1-a_2|\le4\pi|A|$ and $|b_1-b_2|\le C(|A|+|B|)$, since
$b_1-b_2=(B-(a_1+a_2)(a_1-a_2))/(b_1+b_2)$.
This bound for $W_1-W_2$ extends to $\Gamma^2$
by Step~2 of Lemma~\ref{lem:patch}. For $C\delta>1$, \eqref{eq:phase} follows from
Lemma~\ref{lem:analytic}(b).
\end{proof}
The same proof gives
\begin{equation}\label{eq:phaseH}
 \norm{W_1-W_2}_{L^\infty(\Gamma^2)}\le C\norm{H}_{L^2(U_0)}^\theta
\end{equation}
for every set $U_0$ with $|U_0|\ge\mu_0>0$ in a small cube used in the proof of
Lemma~\ref{lem:patch}, with $C$ and $\theta$ depending also on $\mu_0$.
\section{Uniqueness and the upper stability bound}\label{sec:cgo}
\subsection{Transfer of \texorpdfstring{$W_1-W_2$}{W1-W2} to an enclosing sphere}\label{ss:transfer}
To use Lemma~\ref{th:phase}, write $B_r=\{x\in\R^3:|x|<r\}$ for $r>0$, choose $P_*$ with
$\overline{\Omega_{\rm int}}\subset B_{P_*/2}$, so that $K_*/P_*\subset B_{1/2}$, and set
$\Sigma=\partial B_{P_*}$. Put $F=W_1-W_2$ and $d=\norm F_{L^2(\Sigma^2)}$. By \eqref{eq:vol} and Lemma~\ref{lem:analytic}(d),
$F$ is an outgoing Helmholtz solution in $\Omega_{\rm ext}$ in each
variable, without a pole at $x=y$. Continuous
dependence for the exterior Dirichlet problem \cite[Theorem~3.11]{CK}
in each variable gives
\begin{equation}\label{eq:transfer}
 d\le C\norm F_{L^\infty(\Sigma\times\Gamma)}
 \le C\norm F_{L^\infty(\Gamma^2)} .
\end{equation}

Put $x=P_*x'$, $k'=P_*k$,
$q'_j(x')=P_*^2q_j(P_*x')$, $G'_j(x',y')=P_*G_j(P_*x',P_*y')$ and likewise $W'_j$.
This preserves \eqref{eq:green}. Put $d_S=\norm{W'_1-W'_2}_{L^2(S\times S)}$ with $S=\partial B_1$. Then $d_S=d/P_*$.
Until we return to the original variables, we work in these normalized coordinates, that is, we assume
$P_*=1$, replacing $k$ by $P_*k$ and enlarging $M$ if necessary, since fixed dilation preserves
Sobolev norms up to constants.

\begin{lemma}\label{lem:pair}
Let $q_1,q_2\in\K$. For $j=1,2$ let $u_j$ be an $H^2$ solution of
$(\Delta+k^2+q_j)u_j=0$ in a neighborhood of $\overline B_1$.
Then
\begin{equation}\label{eq:pair}
 \left|\int_{B_1}(q_1-q_2)u_1u_2\dd z\right|
 \le C_k d_S\,\norm{u_1}_{H^2(B_1)}\norm{u_2}_{H^2(B_1)} ,
\end{equation}
where $C_k$ depends only on $k$.
\end{lemma}
The proof, for every $k>0$, is in Appendix~\ref{app:flux}. Compare \cite[Lemma~3.2]{HH} and \cite[Lemma~3.1]{HW}.

\subsection{A uniform family of complex geometrical optics solutions}

Let $\mathcal Q_0=(-\pi,\pi)^3$. For $T\ge1$ and $\ell\in\Z^3$, $|\ell|\le T$,
choose orthogonal unit vectors $a,b$ perpendicular to $\ell$. With paired signs, put
\begin{equation}\label{eq:zeta}
 \zeta_{1,2}=-\frac{\ell}{2}
     \ \pm \sqrt{T^2+k^2-\frac{|\ell|^2}{4}}\,b\ \pm\ii T a .
\end{equation}
Then $\zeta_j\cdot\zeta_j=k^2$, $\zeta_1+\zeta_2=-\ell$ and
$|\zeta_j|^2=k^2+2T^2$. For a rotation $\mathsf O$ with $\mathsf Oe_1=a$ put $\mathcal Q_a=\mathsf O\mathcal Q_0\supset\overline B_1$.
\begin{lemma}\label{lem:cgo}
There are $T_0\ge1$ and $C$ such that for $T\ge T_0$ and
$\ell$ as above there are solutions
\begin{equation}\label{eq:cgo}
 u_j(x)=e^{\ii\zeta_j\cdot x}(1+r_j(x)),\qquad
 (\Delta+k^2+q_j)u_j=0
\end{equation}
in $\mathcal Q_a$ with
\begin{equation}\label{eq:cgoest}
 \norm{r_j}_{H^2(\mathcal Q_a)}\le C/T,\qquad
 \norm{u_j}_{H^2(B_1)}\le C(1+T)^2 e^T .
\end{equation}
The constants are uniform in the choice of the orthonormal pair
and in $q_1,q_2\in\K$.
\end{lemma}

\begin{proof}
Following H\"ahner \cite[Section~2]{Ha}, use the exponential basis on $\mathcal Q_a$
with frequencies $\lambda_m=\mathsf O(m+e_1/2)$, $m\in\Z^3$.
This is the rotated Fourier basis multiplied by $e^{\ii a\cdot x/2}$.
For $h\in H^2(\mathcal Q_a)$ supported in $\overline B_{1/2}$, define
$\mathcal S_jh$ by $(\mathcal S_jh)_m=h_m/(|\lambda_m|^2+2\zeta_j\cdot\lambda_m)$, where $h_m$ are
the coefficients of $h$. The divisor has imaginary part of
modulus $2T|m_1+1/2|\ge T$. Integrating by parts without boundary terms, we see that $\nabla h$
has coefficients $\ii\lambda_mh_m$, and likewise for
second derivatives. By Parseval's identity the
partial sums are Cauchy in $H^2$. Hence
\[
 (-\Delta-2\ii\zeta_j\cdot\nabla)\mathcal S_jh=h,
 \qquad \norm{\mathcal S_jh}_{H^2}\le T^{-1}\norm h_{H^2}.
\]
Since $H^2$ is an algebra
uniformly under rotation, $r\mapsto\mathcal S_j(q_j(1+r))$ has
Lipschitz constant at most $CM/T$ on $H^2$, and $\norm{\mathcal S_jq_j}_{H^2}\le CM/T$.
For large $T$ its fixed point $r_j$ gives \eqref{eq:cgo} by substitution
and \eqref{eq:cgoest} by the product rule.
\end{proof}

\subsection{Summation over Fourier modes}\label{sec:sum}
The box $\mathcal Q_a$ rotates with $\ell$, so we sum on
$\T^3=\R^3/(2\pi\Z)^3$ with measure
$(2\pi)^{-3}\dd x$, Fourier coefficients
$\widehat f(m)=(2\pi)^{-3}\int_{\mathcal Q_0}f(x)e^{-\ii m\cdot x}\dd x$
and norms $\norm f_{H^\alpha(\T^3)}^2=\sum_{m\in\Z^3}\av m^{2\alpha}|\widehat f(m)|^2$, where $\av m=(1+|m|^2)^{1/2}$.
\begin{lemma}\label{lem:sum}
Let $T,\Lambda>0$ and $\norm{R_\ell}_{H^2(\T^3)}\le\Lambda$ for all $\ell\in\Z^3$ with $|\ell|\le T$.
Then for every $p\in L^2(\T^3)$,
\begin{equation}\label{eq:sum}
 \sum_{|\ell|\le T}|\widehat{pR_\ell}(\ell)|^2
 \le \Lambda^2\left(\sum_{m\in\Z^3}\av m^{-4}\right)
           \norm p_{L^2(\T^3)}^2 .
\end{equation}
\end{lemma}

\begin{proof}
By convolution and weighted Cauchy--Schwarz,
$|\widehat{pR_\ell}(\ell)|^2\le
\Lambda^2\sum_m\av m^{-4}|\widehat p(\ell-m)|^2$.
Summing first in $\ell$ and using Parseval's identity, we get \eqref{eq:sum}, where the series
converges since $4>3$.
\end{proof}

We use the following estimate in the original variables for Theorems~\ref{th:upper} and~\ref{th:rate}, and adapt its proof for
Theorem~\ref{th:born}.
\begin{lemma}\label{prop:trunc}
There exist constants $C,C_1,T_1>0$ such that for every $T\ge T_1$
and $q_1,q_2\in\K$,
\begin{equation}\label{eq:trunc}
 \norm{q_1-q_2}_{L^2(\R^3)}
 \le C e^{C_1T}d+CM T^{-s}.
\end{equation}
\end{lemma}

\begin{proof}
In normalized coordinates let $p$ be the periodic extension of $q_1-q_2$. Then
$\norm p_{H^s(\T^3)}\le CM$ by compact support and integer-order
differentiation. For $\ell\in\Z^3$, $|\ell|\le T$, take $u_1,u_2$ from Lemma~\ref{lem:cgo}
and set $R_\ell=\chi(r_1+r_2+r_1r_2)$ with
$\chi\in C_c^\infty(B_1)$, $\chi=1$ on $B_{1/2}$.
By the first bound in \eqref{eq:cgoest} and the algebra property,
$\norm{R_\ell}_{H^2(\T^3)}\le C/T$ after zero extension.
Since $u_1u_2=e^{-\ii\ell\cdot x}(1+R_\ell)$ on $\supp p$,
\eqref{eq:pair} and the second bound in \eqref{eq:cgoest} give
$|\widehat p(\ell)+\widehat{pR_\ell}(\ell)|
\le C(1+T)^4e^{2T}d_S$.
We sum the squares over the $O(T^3)$ modes $|\ell|\le T$ and apply Lemma~\ref{lem:sum} with $\Lambda=C/T$ to $\widehat{pR_\ell}(\ell)$. The modes with $|\ell|>T$
contribute at most $T^{-s}\norm p_{H^s(\T^3)}$. Hence
\[
 \norm p_{L^2(\T^3)}
 \le Ce^{C_1T}d_S+CT^{-1}\norm p_{L^2(\T^3)}
       +T^{-s}\norm p_{H^s(\T^3)} .
\]
Absorbing the middle term for large $T$ and undoing the fixed scaling, we obtain \eqref{eq:trunc}.
\end{proof}

\begin{proof}[Completion of the proof of Theorem~\ref{th:upper}]
Lemma~\ref{th:phase} and \eqref{eq:transfer} give $d\le C\delta^\theta$.
If $\delta=0$, then $d=0$, and letting $T\to\infty$ in \eqref{eq:trunc} gives $q_1=q_2$. For
$0<\delta\le\delta_0$ with $\delta_0$ small choose $T=\theta\log(1/\delta)/(2C_1)$.
Then $Ce^{C_1T}d=O(\delta^{\theta/2})$ is at most $CT^{-s}$, so
$\norm{q_1-q_2}_{L^2}\le C[\log(3+\delta^{-1})]^{-s}$.
For $\delta>\delta_0$ this bound follows from $\norm{q_j}_{H^s}\le M$.
Interpolating this bound with $\norm{q_1-q_2}_{H^s}\le2M$, we obtain \eqref{eq:up}.
\end{proof}
\section{Optimality of the logarithmic rate}\label{sec:lower}

We prove Theorem~\ref{th:lower} using a single ball in the support
region. For the
constructions in Section~\ref{sec:lower} and Appendices~\ref{sec:setup}--\ref{sec:necessity}
choose the origin in $\operatorname{int} K_*$ and fix $r_0>0$
with $\overline B_{2r_0}\subset\operatorname{int} K_*$,
so that all rotations of $\Gamma$ stay outside $B_{2r_0}$.
We translate $\Gamma$ along with $K_*$, which
preserves the Sobolev norms, $\Phi$ and the radiation
condition.
Write
$x=(\rho\cos\varphi,\rho\sin\varphi,z)$ with $\rho\ge0$.
Fix a nonzero real
$\psi\in C_c^\infty(\{\rho>0,\ \rho^2+z^2<r_0^2\})$, extended by zero.
To keep the $H^s$ norm bounded in $N$, for $N\in\{1,2,\ldots\}$ set
\begin{equation}\label{eq:examples}
 q_N^\pm(x)=\pm\gamma N^{-s}\psi(\rho,z)\cos(N\varphi)
\end{equation}
with a fixed $\gamma>0$ chosen in Lemma~\ref{lem:size}. As $q_N^\pm=0$
for small $\rho$, they are smooth on $\R^3$.

\begin{lemma}\label{lem:size}
For a sufficiently small fixed $\gamma>0$, the functions
\eqref{eq:examples} belong to $\K$ for all $N$. For every
$0\le t\le s$ they obey \eqref{eq:lo1} with $c$ independent of $N$ and $t$.
\end{lemma}

\begin{proof}
Put $p_N=q_N^+-q_N^-$. The support stays away from the axis, so
$\norm{\partial^\beta p_N}_2\le C_\beta\gamma N^{|\beta|-s}$ for each multi-index $\beta$. Conversely,
$\partial_\varphi=-x_2\partial_{x_1}+x_1\partial_{x_2}$ has bounded
coefficients on the support, and
$\norm{\partial_\varphi^s p_N}_2=c_\psi\gamma$ with $c_\psi>0$.
Hence $c\gamma\le\norm{p_N}_{H^s}\le C\gamma$ and $\norm{p_N}_{H^{2s}}\le C\gamma N^s$.
Choose $\gamma$ so small that $q_N^\pm\in\K$. With
$\theta=s/(2s-t)$, Fourier interpolation gives
$\norm{p_N}_{H^s}\le\norm{p_N}_{H^t}^{\theta}
\norm{p_N}_{H^{2s}}^{1-\theta}$.
With the bounds above this gives \eqref{eq:lo1}, uniformly in $t$ since $1/2\le\theta\le1$.
\end{proof}

\begin{lemma}\label{lem:rotation}
The potentials in Lemma~\ref{lem:size} satisfy \eqref{eq:lo2} with $b,C>0$
independent of $N$.
\end{lemma}

\begin{proof}
Let $O_\alpha$ denote rotation about the third axis through angle $\alpha$, also for $\alpha\in\C$. For fixed $N$ and $x,y\in\Gamma$ set
$g(\alpha)=(W_{q_N^+}-W_{q_N^-})(O_\alpha x,O_\alpha y)$.
We use Lemma~\ref{lem:analytic}(a),(b) with $K_*$ replaced by $\overline B_{r_0}$,
$\mathcal O=B_{3r_0/2}$ and $\mathcal E$ the compact rotation orbit of
$\Gamma$. For $q=q_N^\pm$ and $\alpha\in\R$, rotational invariance and uniqueness give
$W_q(O_\alpha x,O_\alpha y)=W_{q\circ O_\alpha}(x,y)$, also for $x=y$ by continuity.
Since $q_N^\pm\circ O_{\pi/N}=q_N^\mp$, we have $g(\alpha+\pi/N)=-g(\alpha)$, so
the Fourier coefficients $\widehat g(j)$ of $g$ vanish unless $j$ is an odd multiple of $N$.
Since $|O_\alpha x-O_{\re\alpha}x|\le2|x||\im\alpha|$ for
$|\im\alpha|\le1$, $g$ is uniformly bounded and holomorphic for
$|\im\alpha|\le b$ with $b=\min\{1/2,\eta/(4\max_\Gamma|x|)\}$.
Shifting $[0,2\pi]$ by $-\ii b\operatorname{sgn}j$, we get $|\widehat g(j)|\le Ce^{-b|j|}$ and thus
$|g(0)|\le 2C e^{-bN}/(1-e^{-2bN})$, hence \eqref{eq:lo2}.
\end{proof}

\begin{proof}[Proof of Theorem~\ref{th:lower}]
Lemmas~\ref{lem:size} and~\ref{lem:rotation} give the asserted examples.
The upper bounds in \eqref{eq:sharp} follow from \eqref{eq:up} and the reverse triangle inequality
\begin{equation}\label{eq:compare}
 \norm{\M_U(q_1)-\M_U(q_2)}_{L^2(U)}
 \le \norm{\mathcal C_U(q_1)-\mathcal C_U(q_2)}_{L^2(U)} .
\end{equation}
For small $\eps$ and $N=\lceil b^{-1}\log(C/\eps)\rceil$ with $C$ large, \eqref{eq:lo2} gives $\norm{\mathcal A(q_N^+)-\mathcal A(q_N^-)}_{L^2(U)}\le\eps$ for both data maps, while $\norm{q_N^+-q_N^-}_{H^t}\ge c_t[\log(1/\eps)]^{-(s-t)}$ by \eqref{eq:lo1}.
\end{proof}

\section{Reconstruction error and finite sampling}\label{sec:samples}

We prove the upper bound and the first two lower
bounds of Theorem~\ref{th:rate}, which form
Lemma~\ref{th:sample}. With $\norm\cdot_m$, $\mathfrak R_t(Z,\eps)$, $R_t(m,\eps)$ and $L$ as in
Section~\ref{sec:model}, let $\mathcal Y=L^2(U;\R)$ for $\M_U$ and $\mathcal Y=L^2(U;\C)$ for $\mathcal C_U$. A minimum-residual fit to $g\in\mathcal Y$ is a minimizer of $\norm{\mathcal A(\cdot)-g}_{\mathcal Y}$ over $\K$, and likewise for $\mathcal A_Z$ and $\norm\cdot_m$.
For $0\le t<s$ and a noise level $\eps>0$ define
\[
 \mathfrak R_t(\eps)=
 \inf_{\mathcal R:\mathcal Y\to H^t(\R^3;\R)}
 \ \sup_{\substack{q\in\K,\ e\in \mathcal Y\\\norm e_{\mathcal Y}\le\eps}}
       \norm{\mathcal R(\mathcal A(q)+e)-q}_{H^t}.
\]

\begin{corollary}\label{cor:minimax}
For $0\le t<s$, every $\eps>0$ and either data map,
$\tfrac12\omega_t^{\mathcal A}(2\eps)
 \le\mathfrak R_t(\eps)\le\omega_t^{\mathcal A}(2\eps)$.
In particular $\mathfrak R_t(\eps)\asymp L^{-(s-t)}$ as $\eps\downarrow0$.
\end{corollary}

\begin{proof}
By compactness of $\K$ in $C^0$, Lemma~\ref{lem:analytic}(c) and \eqref{eq:compare},
minimum-residual fits exist for $\mathcal A$ and $\mathcal A_Z$. Let $\widehat q$ be such a fit to $g\in\mathcal Y$. If $\norm{\mathcal A(q)-g}_{\mathcal Y}\le\eps$, then
$\norm{\mathcal A(\widehat q)-\mathcal A(q)}_{\mathcal Y}\le2\eps$, which gives the upper bound by \eqref{eq:mod}.
For the lower bound, if $q_1,q_2\in\K$ and $\norm{\mathcal A(q_1)-\mathcal A(q_2)}_{\mathcal Y}\le2\eps$, then
$g=(\mathcal A(q_1)+\mathcal A(q_2))/2$ is admissible for both, so
$\max_j\norm{\mathcal R(g)-q_j}_{H^t}\ge\frac12\norm{q_1-q_2}_{H^t}$ for every $\mathcal R$.
Apply \eqref{eq:sharp} with $2\eps$ in place of $\eps$.
\end{proof}

\paragraph{Common sampling argument.}
Let $E_0$ be the support of a finite nonzero nonatomic measure on a compact
metric space, and $E$ a full-measure subset of $E_0$. For a complex
$d$-dimensional subspace of $C(E_0)$ and $m\ge2d$ we can choose distinct
$z_1,\dots,z_m\in E$ such that every member $g$ satisfies
\begin{equation}\label{eq:norming}
 \sup_{E_0}|g|\le\sqrt{2(d+1)}\,\norm{(g(z_i))_i}_m .
\end{equation}
If $d=0$, any distinct points suffice. Otherwise write $f$ for a column of basis values and $^*$ for conjugate
transpose. Put $\mathfrak G=\sum_i f(z_i)f(z_i)^*$ and choose the points with $\det\mathfrak G$
at least $m/(m+1)$ times its positive maximum on $E_0^m$, so that replacing one point multiplies $\det\mathfrak G$ by at most $1+1/m$. This is possible
because the evaluation vectors span $\C^d$ and removing finitely many
points from $E$ leaves a dense subset of $E_0$. Thus a maximizing
tuple can be approximated by distinct points.
For $z\in E_0$ set $u=\mathfrak G^{-1/2}f(z)$, $u_i=\mathfrak G^{-1/2}f(z_i)$. Replacing $z_i$ by $z$
multiplies $\det\mathfrak G$ by
\[
 \det(I-u_i u_i^*+uu^*)=(1-\norm{u_i}^2)(1+\norm u^2)+|u_i^*u|^2\le 1+1/m .
\]
Summing over $i$ with $\sum u_i u_i^*=I$ and $\sum\norm{u_i}^2=d$, we get $(m-d+1)\norm u^2\le d+1$,
and hence $m\norm u^2\le2(d+1)$ since $m\ge2d$.
If $c\in\C^d$ and $g(z)=c^*f(z)$, then $\norm{\mathfrak G^{1/2}c}=\sqrt m\,\norm{(g(z_i))_i}_m$,
so $|c^*f(z)|\le\norm{\mathfrak G^{1/2}c}\norm u$ proves \eqref{eq:norming}.

For the lower bounds let $n_{\rm b}\ge1$ be an integer and subdivide a fixed cube
in $\operatorname{int}K_*$ into $\lceil n_{\rm b}^{1/3}\rceil^3$ equal subcubes of
side $h$. For $n_{\rm b}$ of them with lower corners $x_j$ and unit $a\in\R^{n_{\rm b}}$ let
$v_a(x)=\gamma h^{s-3/2}\sum_{j=1}^{n_{\rm b}}a_j\psi_0((x-x_j)/h)$, with fixed small $\gamma>0$ and real $\psi_0\in C_c^\infty((0,1)^3)\setminus\{0\}$.

\begin{lemma}\label{th:sample}
For $0\le t<s$, every integer $m\ge1$, every $0<\eps\le e^{-1}$ and either data map,
\[
 c_t\max\{m^{-(s-t)/3},L^{-(s-t)}\}
 \le R_t(m,\eps)
 \le C_t\max\{m^{-(s-t)/4},L^{-(s-t)}\}.
\]
For each $m\ge1$ there is a list $Z$ of $m$
distinct pairs in $U$, independent of $\eps$, such that the upper bound
holds for $\mathfrak R_t(Z,\eps)$ for both maps and all
$0<\eps\le e^{-1}$.
\end{lemma}

\begin{proof}
\emph{Upper bound.}
As in the proof of Lemma~\ref{lem:patch}, choose a small cube
meeting $U$ in a set $U_0$ with $|U_0|\ge c$. On this cube
$H=|G_1|^2-|G_2|^2$ admits, for every $p\ge1$, a Taylor polynomial $P_p$ of
total degree $p$ with $|H-P_p|\le C2^{-p}$ by Cauchy's estimates on
lines through the center, shrinking the fixed charts if necessary.

To obtain one list for all $\eps$, we divide it into blocks, one for each
degree $2^i$. For $1\le i\le j$ put
\begin{equation}\label{eq:blocks}
 m_{i,j}=\Big\lfloor\frac m3\big(i^{-2}+16^{\,i-j}\big)\Big\rfloor ,
 \qquad\text{so that}\qquad
 \sum_{i=1}^{j} m_{i,j}\le\frac m3\Big(\frac{\pi^2}6+\frac{16}{15}\Big)<m .
\end{equation}
Here $i^{-2}$ keeps the noise on the $i$th block below $Ci\eps$.
Let $i_{\max}$ be the largest $j$ with $m_{i,j}\ge2\binom{2^i+4}4$ for
$1\le i\le j$, and put $m_i=m_{i,i_{\max}}$. Since $\binom{2^i+4}4\le C16^i$, the term $16^{\,i-j}$ allows all $j$ with $16^j\le cm$, so $i_{\max}$ exists for
$m\ge m_0$ and $2^{i_{\max}}\ge cm^{1/4}$, with absolute $m_0,c>0$. For $m<m_0$ any list suffices since $\norm q_{H^s}\le M$ on $\K$.
For $i=1,\dots,i_{\max}$ in turn apply \eqref{eq:norming} to the
$\binom{2^i+4}4$-dimensional space of polynomials of degree at most $2^i$ on the support of surface product measure
restricted to $U_0$, with $m_i$ nodes in $U_0$ different from those
already chosen. Further distinct points of $U_0$ complete a list
$Z$ of length $m$, which depends only on $m$ and $U_0$.

To bound the error for this list let $0<\eps\le e^{-1}$. If $L<2$, $\norm q_{H^s}\le M$ suffices.
Otherwise let $i\le i_{\max}$ be the largest integer with $2^i\le L$ and
put $p=2^i$, so that $p\ge\frac12\min(cm^{1/4},L)$. If
$\norm{\mathcal A_Z(q_1)-\mathcal A_Z(q_2)}_m\le2\eps$ for either data map and $q_1,q_2\in\K$, then $\norm{(H(z))_{z\in Z}}_m\le
C\eps$ by boundedness of both fields on the cube. Since $m_i\ge1$, \eqref{eq:blocks} gives $m_i\ge m/(6i^2)$, so the norm of $H$ on the $i$th block is at most
$(m/m_i)^{1/2}C\eps\le Ci\eps$, and that of $P_p$
is at most $C(i\eps+2^{-p})$.
By \eqref{eq:norming} and $|H-P_p|\le C2^{-p}$, $\norm H_{L^2(U_0)}$
is at most $Cp^2(i\eps+2^{-p})\le Ce^{-p/2}$, since $i\le p$ and
$\eps\le e^{-p}$. By \eqref{eq:phaseH},
$\norm{W_{q_1}-W_{q_2}}_{L^\infty(\Gamma^2)}\le Ce^{-c'p}$ with some $c'>0$.
Taking $T=c'p/(2C_1)$ in \eqref{eq:trunc} after
\eqref{eq:transfer} makes the first term $O(e^{-c'p/2})$, and interpolating between $L^2$ and $H^s$ we get
$\norm{q_1-q_2}_{H^t}\le C_tp^{-(s-t)}$, where $\norm q_{H^s}\le M$ suffices for bounded $p$. Taking for $q_1$ the
fit as in Corollary~\ref{cor:minimax} and for $q_2$ the true potential, we get the upper bound.

\emph{Lower bounds.}
Take $N\asymp L$ with $Ce^{-bN}\le2\eps$ in \eqref{eq:lo2}.
The midpoint argument of Corollary~\ref{cor:minimax} and \eqref{eq:lo1} give
$\mathfrak R_t(Z,\eps)\ge c_tL^{-(s-t)}$ for every list $Z$.

For the bound $c_tm^{-(s-t)/3}$ take $n_{\rm b}=2m+1$, so that $h\asymp m^{-1/3}$.
By disjoint supports and derivative scaling,
$c\gamma\le\norm{v_a}_{H^s}\le C\gamma$ and
$\norm{v_a}_{H^{2s}}\le C\gamma h^{-s}$, uniformly in $a,n_{\rm b}$.
For small $\gamma$ all $v_a$ are in $\K$. Interpolating $H^s$
between $H^t$ and $H^{2s}$ as in Lemma~\ref{lem:size} gives
$\norm{v_a}_{H^t}\ge c_t\gamma h^{s-t}$.
For any fixed list $Z$ the sampled data $\mathcal A_Z(v_a)$ are continuous in $a\in S^{2m}$ by
Lemma~\ref{lem:analytic}(c) and take values in $\R^{2m}$, padding
real observations with zeros. By the Borsuk--Ulam theorem $\mathcal A_Z(v_a)=\mathcal A_Z(v_{-a})$ for some $a$.
Since $v_{-a}=-v_a$, we get $\mathfrak R_t(Z,\eps)\ge c_t\gamma h^{s-t}$.
\end{proof}

\section{Comparison with the linearized problem}\label{sec:born}

For $q\in L^2(K_*;\R)$ and $x,y\in\R^3\setminus K_*$ define
\begin{equation}\label{eq:born}
 \dot W[q](x,y)=\int_{K_*}\Phi(x,z)q(z)\Phi(z,y)\dd z,\qquad
 \dot M[q](x,y)=\re\big(e^{-\ii k|x-y|}\,\dot W[q](x,y)\big).
\end{equation}
Both are continuous on $\Gamma^2$, since $K_*$ and $\Gamma$ are disjoint.
For directions $q\in\K$ they give the first variations of the two data
maps at zero, after restriction to $U$. Indeed, expanding the resolvent
in \eqref{eq:vol} gives $W_{\tau q}=\tau\dot W[q]+O(\tau^2)$ uniformly
on $\Gamma^2$ for $q\in\K$ as $\tau\to0$ in $\R$. Since
$\overline{\Phi(x,y)}/|\Phi(x,y)|=e^{-\ii k|x-y|}$ and
$|\Phi|\ge(4\pi\operatorname{diam}\Gamma)^{-1}$ on $\Gamma^2\setminus\D$, with $\D$ as in Section~\ref{sec:intro},
differentiating the modulus gives
$|G_{\tau q}|-|\Phi|=\tau\dot M[q]+O(\tau^2)$ uniformly on $\Gamma^2\setminus\D$. Up to
the factor $2|\Phi|$, $\dot M[q]$ is the first-order term for the squared
modulus in \cite[Section~3.1, (7) and (8)]{SY}, with background field
$\Phi(\cdot,y)$.

For $q\in L^2(K_*;\R)$ we write
$\dot{\mathcal C}_U(q)=\dot W[q]|_U$ and $\dot\M_U(q)=\dot M[q]|_U$.
We define $\mathcal A_Z$, $\dot{\mathfrak R}_t(Z,\eps)$,
$\dot R_t(m,\eps)$ and
$\dot{\mathfrak R}_t(\eps)$ for these two maps as in
Sections~\ref{sec:model} and~\ref{sec:samples}, with $\mathbb F=\C$
for $\dot{\mathcal C}_U$ and $\mathbb F=\R$ for $\dot\M_U$.
Fix a lower bound $\mu>0$ for $|U|$. In this section constants depend only on $\Gamma,K_*,k,M,s,t,\mu$.

\begin{theorem}\label{th:born}
Let $0\le t<s$ and let $\mathcal A$ be $\dot{\mathcal C}_U$ or
$\dot\M_U$. Then there exist $c_t,C_t>0$ such that for every measurable
$U\subset\Gamma^2\setminus\D$ with $|U|\ge\mu$, every $m\ge1$ and
every $0\le\eps\le e^{-1}$,
\begin{equation}\label{eq:born-rate}
 c_t\max\{m^{-(s-t)/3},L^{-(s-t)}\}
 \le \dot R_t(m,\eps)
 \le C_t\max\{m^{-(s-t)/3},L^{-(s-t)}\}.
\end{equation}
The upper bound holds for both maps with one common list of $m$
distinct pairs in $U$, depending on $m$, $\eps$ and $U$. Both maps are injective on $\K$, and
$c_tL^{-(s-t)}\le\dot{\mathfrak R}_t(\eps)\le C_tL^{-(s-t)}$ for
$0<\eps\le e^{-1}$.
\end{theorem}

\begin{lemma}\label{lem:born-rank}
There is $C_0>0$ such that for each integer $p\ge1$ there are a real-linear map
$\Pi_p:L^2(K_*;\R)\to\R^{N_p}$ with $N_p\le C_0p^3$ and functions
$w_{p,n}\in C(\Gamma^2;\C)$ with the following property. For $q\in L^2(K_*;\R)$ put
$\dot W_p[q]=\sum_{n=1}^{N_p}(\Pi_pq)_nw_{p,n}$. Then $\dot W_p[q]$ and
$\re(e^{-\ii k|x-y|}\dot W_p[q])$ differ from $\dot W[q]$
and $\dot M[q]$, respectively, by at most $C2^{-p}\norm q_{L^2(K_*)}$ on $\Gamma^2$.
\end{lemma}

\begin{proof}
Partition $K_*$ into finitely many measurable pieces $E$ in cubes with center $z_0$ and
half-side $h>0$ so small that the kernel $\Phi(x,z)\Phi(z,y)$ is uniformly
bounded and holomorphic in $z\in\C^3$ for $\norm{z-z_0}_\infty<2h$
by separation from $\Gamma$. Its Taylor coefficients are continuous
in $x,y$. The truncation error at degree $p$ in each variable is $O(2^{-p})$
by geometric summation. Integrating the Taylor polynomials against $q$ uses the $(p+1)^3$
real moments $\int_E(z-z_0)^\alpha q(z)\dd z$, $0\le\alpha_i\le p$, per piece with error at most $C2^{-p}\norm q_{L^2}$,
also after taking the rotated real part.
\end{proof}

\begin{lemma}\label{lem:born-sample}
There are $C_2,C$ such that for every integer $p\ge1$, every
$m\ge C_2p^3$ and every measurable $U\subset\Gamma^2\setminus\D$ with
$|U|>0$ there is a list $Z$ of $m$ distinct pairs in $U$ with the
following property. If $v\in\K-\K$, $\eps\ge0$ and $\mathcal A$ is
$\dot{\mathcal C}_U$ or $\dot\M_U$ with
$\norm{\mathcal A_Z(v)}_m\le2\eps$, then
\begin{equation}\label{eq:born-sample}
 \norm{\mathcal A(v)}_{L^\infty(U)}\le Cp^{3/2}(\eps+2^{-p}).
\end{equation}
\end{lemma}

\begin{proof}
On the support of product surface measure restricted to $U$, the
complex span of the functions $w_{p,n}$ and $\re(e^{-\ii k|x-y|}w_{p,n})$ from Lemma~\ref{lem:born-rank} has dimension at most $2C_0p^3$.
Hence \eqref{eq:norming} applies with nodes in $U$ and $C_2=4C_0$.
Since the support covers $U$ up to a null set and
the approximation error on $\K-\K$ is $O(2^{-p})$ both pointwise
and in sampled norm, \eqref{eq:born-sample} follows.
\end{proof}

\begin{lemma}\label{lem:born-stab}
For each $0\le t<s$ there is $C_t$ such that for every measurable
$U\subset\Gamma^2\setminus\D$ with $|U|\ge\mu$, every $v\in\K-\K$ and
$\mathcal A=\dot{\mathcal C}_U$ or $\dot\M_U$, we have
$\norm v_{H^t}\le C_t[\log(3+\dot\delta^{-1})]^{-(s-t)}$ with $\dot\delta=\norm{\mathcal A(v)}_{L^2(U)}$,
where $[\log(3+\dot\delta^{-1})]^{-(s-t)}=0$ for $\dot\delta=0$.
\end{lemma}

\begin{proof}
We first prove $\norm{\dot W[v]}_{L^\infty(\Gamma^2)}\le C\dot\delta^\theta$ with some $\theta>0$.
Write $\dot W[v]=a+\ii b$ with $a,b$ real on $\Gamma^2$. By \eqref{eq:born},
$\norm v_{L^1}\le C$ and the distance bound in the proof of Lemma~\ref{lem:analytic},
$a,b$ extend as uniformly bounded holomorphic functions
near $\Gamma^2$, as $a_q,b_q$ do after \eqref{eq:ab}. The propagation argument in Lemma~\ref{lem:patch}
therefore gives the claim
for complex data. For modulus data put $r=|x-y|$, $A=\cos(kr)a$ and $B=(\sin(kr)/r)b$, so that
$A+rB=\dot M[v]$. We use \eqref{eq:separate} with $\eta_0=\dot\delta\le1$ and $U_0\subset U$ from Step~1 of
Lemma~\ref{lem:patch}. Both $\cos(kr)$ and $\sin(kr)/r$ are entire in $r^2$ and, since $k>0$,
at least $c>0$ for $0\le r\le r_1$ with $r_1>0$ small. Propagation from
near $\D$ gives the same estimate, which for $\dot\delta>1$ follows from the
uniform bound for $\dot W[v]$.

To bound $\norm v_{H^t}$, note that $\dot W[v]$ is symmetric and outgoing in each variable without
a pole, so \eqref{eq:transfer} holds for it. Under the scaling of
Section~\ref{sec:cgo} it transforms as $W_q$. In normalized coordinates let
$u_j(x)=e^{\ii\zeta_j\cdot x}$ with $\zeta_j$ from \eqref{eq:zeta}. By \eqref{eq:source} for $q=0$ in
Appendix~\ref{app:flux}, $u_j(z)=\int_S\Phi(z,y)f_j(y)\dd S_y$ on $\overline B_1$ with $f_j=\partial_\nu u_j-D(u_j|_S)$, where $D$ is defined in
Appendix~\ref{app:flux}. By \eqref{eq:fluxnorm},
$\norm{f_j}_{L^2(S)}\le C_k\norm{u_j}_{H^2(B_1)}$. The kernel $\Phi$ is bounded on $\supp v\times S$ since $\supp v\subset B_{1/2}$, and Fubini's theorem gives
\[
 \int_{B_1}v(z)u_1(z)u_2(z)\dd z=\int_{S\times S}\dot W[v](x,y)f_1(x)f_2(y)\dd S_x\dd S_y .
\]
The left side is $(2\pi)^3\widehat v(\ell)$ since $\zeta_1+\zeta_2=-\ell$.
As in Lemma~\ref{prop:trunc} with $r_1=r_2=0$, summation and the tail
estimate give $\norm v_{L^2}\le C(e^{C_1T}\dot\delta^\theta+T^{-s})$
for all sufficiently large $T$. For $\dot\delta=0$ let $T\to\infty$.
For small $\dot\delta>0$ take $T=\theta\log(1/\dot\delta)/(2C_1)$
and interpolate as in Theorem~\ref{th:upper}. For the remaining
$\dot\delta$ use $\norm v_{H^s}\le 2M$.
\end{proof}
This proof separates $A$ from $B$ by continuing $|x-y|$ as $-|x-y|$ across the source, whereas in \cite[Theorem~2.1]{NS26} intensities at two distant points give a linear system with a sine determinant.

\begin{proof}[Proof of Theorem~\ref{th:born}]
Both maps are continuous from $\K$ in $C^0$ to $C(\Gamma^2)$
before restriction by \eqref{eq:born}. Since $\K$ is compact in $C^0$, minimum-residual fits
exist, as in the proof of Corollary~\ref{cor:minimax}. Lemma~\ref{lem:born-stab} gives injectivity and
the upper bound for $\dot{\mathfrak R}_t(\eps)$. For the upper bound in \eqref{eq:born-rate} take
$p=\lfloor c\min(m^{1/3},L)\rfloor$ with $0<c\le1$ and $C_2c^3\le1$, so that
$m\ge C_2p^3$ in Lemma~\ref{lem:born-sample}. The list depends on $\eps$ through $p$, as we use one block only.
For $p\ge1$ the fit differs from the truth by at most $2\eps$ in
sampled data. Since $p\le L$ gives $\eps\le e^{-p}\le2^{-p}$, the fitted and true data differ by at most
$Cp^{3/2}2^{-p}\le Ce^{-p/2}$ in $L^\infty(U)$
by Lemma~\ref{lem:born-sample}. Lemma~\ref{lem:born-stab}
and, for bounded $p$, $\norm q_{H^s}\le M$ now give the upper bound in \eqref{eq:born-rate}.

The bump construction gives the lower
bounds by linear algebra, with $h,\gamma,v_a$ as before Lemma~\ref{th:sample} and their bounds from its proof. Use $n_{\rm b}=2m+1$ for the null space of the
sampled map, or, for $\eps>0$, $n_{\rm b}=N_p+1$ for the null space of
$\Pi_p$ with $p=\lceil C_3 L\rceil$. Take a real
unit coefficient vector $a$ in this null space. In the second case the side
length $h$ is at least $c/p$ and both fields of $v_a$ are bounded by
$C'2^{-p}\le\eps/\max(1,|\Gamma|)$ by Lemma~\ref{lem:born-rank}
for large $C_3$, with $|\Gamma|$ the area of $\Gamma$. Thus zero data are admissible for $\pm v_a$, even for
data on $U$ in the second case, and the error is at least $\norm{v_a}_{H^t}\ge c_t\gamma h^{s-t}$, which
gives the claimed rates.
\end{proof}

Fix $0\le t<s$. For $A>0$,
$L\ge1$, $\eps=e^{-L}$ and a data map $\mathcal A$, let
$m_{\mathcal A}(A,L)$ be the least $m$ such that some list $Z$ of $m$
pairs in $\Gamma^2\setminus\D$ satisfies $\mathfrak R_t(Z,\eps)\le AL^{-(s-t)}$, with $\dot{\mathfrak R}_t$ in place of $\mathfrak R_t$ for a linearized map, and $m_{\mathcal A}(A,L)=\infty$ if there is no such
list. This number is independent of $U$.

\begin{corollary}\label{cor:born}
Let $0\le t<s$. There is $A_1$ such that for every $A\ge A_1$ there
are $c_A,c'_A>0$, depending also on $A$, with
\[
 c_AL^3\le m_{\dot{\mathcal A}}(A,L)\le CL^3,\qquad
 c_A\frac{L^4}{(\log L)^8}\le m_{\mathcal A}(A,L)\le CL^4
\]
for $L\ge L_t$ with $L_t$ from Theorem~\ref{th:rate}, where $(\mathcal A,\dot{\mathcal A})$ is
$(\mathcal C_U,\dot{\mathcal C}_U)$ or $(\M_U,\dot\M_U)$. In
particular
$m_{\mathcal A}(A,L)/m_{\dot{\mathcal A}}(A,L)\ge c'_AL/(\log L)^8
\to\infty$ as $L\to\infty$. The upper bounds hold already for lists of
distinct pairs in $U$.
\end{corollary}

\begin{proof}
Take $A_1$ to be the larger of the upper-bound constants in
Theorems~\ref{th:born} and~\ref{th:rate}. For $L\ge L_t$ the respective lists of
$\lceil L^3\rceil$ and $\lceil L^4\rceil$ pairs give the upper bounds.
The lower bounds follow from \eqref{eq:born-rate}, which gives $c_tm^{-(s-t)/3}\le AL^{-(s-t)}$, and from
\eqref{eq:necessary}.
\end{proof}

\newcommand{\tp}{^{\top}}
\newcommand{\Hs}{\mathsf H}
\newcommand{\Vs}{\mathsf V}
\newcommand{\Om}{\mathsf\Omega}
\newcommand{\fd}{\mathfrak d}
\newcommand{\bom}{\boldsymbol\omega}
\newcommand{\Kh}{\widehat{\mathfrak K}}
\newcommand{\mv}{_{\rm mov}}
\newcommand{\Gs}{\mathsf G}
\newcommand{\Zs}{\mathsf Z}
\newcommand{\Cs}{\mathsf C}
\newcommand{\Qs}{\mathsf Q}
\newcommand{\vp}{\varpi}
\newcommand{\ctl}{c_{\rm tl}}
\newcommand{\rn}{\rho_n}
\newcommand{\bft}{\boldsymbol\xi}
\newcommand{\bff}{\mathbf f}
\newcommand{\Pset}{\mathfrak P}
\newcommand{\cV}{\mathcal V}
\newcommand{\cJ}{\mathcal J}
\newcommand{\Tv}{\mathcal T_{\Vs}}
\newcommand{\Tg}{\mathcal T_{\Gs}}

\section{The third lower bound in Theorem~\ref{th:rate}}\label{ss:finish}

\subsection{A matrix estimate for two potentials}
For fixed positive integers $m,n$ put $d=(n+1)^2$, $D_n=\max\{m^{1/4},\log n\}$ and
$H_n=D_n(\log n)^2$, where $D_n,H_n$ also depend on $m$. The frequency of the core potential will be $H_n$ times a factor tending slowly to infinity, which is removed at the end of Appendix~\ref{sec:necessity}. Symmetric matrices of order at least $2D_n^2$ have more than $2m$ free
entries, and each of the two shells in Appendix~\ref{sec:setup} contributes a factor $\log n$ to $H_n$. The maximum with $\log n$ serves to absorb the factors $n^{C\log n}$ in that appendix. By Lemma~\ref{b:finite} there are constants $c_q,c_*>0$, independent of $m$ and $n$, uniformly bounded vectors
$\bff(y)\in\C^d$ for $y\in\Gamma$, the coefficients of $\Phi(\cdot,y)$ in the regular waves of Appendix~\ref{sec:setup} of degree at most $n$, and, for $q\in\K$ supported in a fixed interior ball $B_R$ with
$\norm q_\infty\le c_q$, a symmetric matrix $\mathsf T_n(q)$ such that $\mathsf P_n\mathsf T_n(q)$ is exponentially close to $W_q$ by \eqref{eq:physical-end}, where $(\mathsf P_n X)(x,y)=\bff(x)\tp X\bff(y)$.
Matrix norms are Frobenius norms. Put $C_\Xi=\sup_{n\ge1,\,y\in\Gamma}\norm{\bff(y)}^2$, finite by \eqref{eq:incident}. For tests $\Xi_j=\Xi_j\tp\in\C^{d\times d}$ put
$F_j(q)=\re\tr(\Xi_j\mathsf T_n(q))$, $1\le j\le 2m$, and $F=(F_1,\ldots,F_{2m})$.
We prove the next lemma in Appendix~\ref{sec:necessity}.

\begin{lemma}\label{lem:uniformshell}
Fix $0\le t<s$.
There are $\eta\in(0,1]$, $c>0$ and $n_0$, independent of $m$ and of the
tests, such that for all $n\ge n_0$, all $m\ge1$ with $H_n\le\eta n$, and all $\Xi_1,\ldots,\Xi_{2m}$ with
$\norm{\Xi_j}\le C_\Xi$, there are $q_\pm\in\K$ supported
compactly in $B_R$, with $\norm{q_\pm}_\infty\le c_q$ and
\[
 \norm{F(q_+)-F(q_-)}_2\le e^{-cn},\qquad
 \norm{q_+-q_-}_{H^t}\ge\eta H_n^{-(s-t)} .
\]
\end{lemma}

\subsection{From the matrix estimate to point pairs}
\begin{proof}[Completion of the proof of Theorem~\ref{th:rate}]
Lemma~\ref{th:sample} gives the upper bound and the first two lower bounds. For the third, given pairs $(x_i,y_i)\in\Gamma^2\setminus\D$, $1\le i\le m$, we construct two potentials with close fields at these pairs.
Set $n=\lceil C_* L\rceil$, with $C_*>1$ fixed so large that
$C_*\min(c,c_*)>1$, where $c$ is from Lemma~\ref{lem:uniformshell}. Then $e^{-cn}+e^{-c_*n}=o(\eps)$. Write $h_L=m^{1/4}(\log L)^2$. Let $\log L\ge1$. If $h_L\ge\eta L/4$, then
$h_L^{-(s-t)}\le(4/\eta)^{s-t}L^{-(s-t)}$ and the lower bound $c_tL^{-(s-t)}$ suffices. If
$m^{1/4}\le\log L$, then $m^{1/3}\le m^{1/4}(\log L)^{1/3}\le h_L$ and the
lower bound $c_tm^{-(s-t)/3}$ suffices. Otherwise, $H_n/h_L\le(\log n/\log L)^3\to1$ as $L\to\infty$, so
$H_n\le 2h_L\le\eta n$ for large $L$. Take $\Xi_{2i-1}=\frac12(\bff(y_i)\bff(x_i)\tp+\bff(x_i)\bff(y_i)\tp)$ and $\Xi_{2i}=-\ii\Xi_{2i-1}$.
Since $\mathsf T_n(q)$ is symmetric, $F_{2i-1}(q)+\ii F_{2i}(q)=(\mathsf P_n\mathsf T_n(q))(x_i,y_i)$. Lemma~\ref{lem:uniformshell} gives
$q_\pm$ with $\norm{q_+-q_-}_{H^t}\ge\eta(2h_L)^{-(s-t)}$ and, by
\eqref{eq:physical-end} and $C_*\min(c,c_*)>1$,
\[
\max_i|W_{q_+}(x_i,y_i)-W_{q_-}(x_i,y_i)|\le e^{-cn}+2Ce^{-c_*n}\le 2\eps .
\]
By the reverse triangle inequality, $\bigl||G_{q_+}(x_i,y_i)|-|G_{q_-}(x_i,y_i)|\bigr|\le2\eps$ for $1\le i\le m$.
As in the proof of Corollary~\ref{cor:minimax}, the error is at least $\frac12\norm{q_+-q_-}_{H^t}$, which gives the third bound.
\end{proof}

\appendix
\section{Surface representation for the bilinear estimate}\label{app:flux}
To prove Lemma~\ref{lem:pair}, we represent $u_1,u_2$ by sources on the unit sphere $S$. In the normalized coordinates of Section~\ref{sec:cgo} let $D$ be the
Dirichlet-to-Neumann map $g\mapsto\partial_\nu\widetilde u|_S$, where $\widetilde u$ is the unique outgoing solution of
$(\Delta+k^2)\widetilde u=0$ in $|x|>1$ with $\widetilde u=g$ on $S$ \cite[Theorem~3.11]{CK} and $\nu$ points out of
$B_1$. By separation of variables, $D$ multiplies real spherical harmonics of degree $l$ by
$k(h_l^{(1)})'(k)/h_l^{(1)}(k)=l-kh_{l+1}^{(1)}(k)/h_l^{(1)}(k)$.
The outgoing spherical Hankel function $h_l^{(1)}$ has no zero on $(0,\infty)$ and satisfies
$h_l^{(1)}(k)\sim-\ii(2l-1)!!\,k^{-l-1}$ as $l\to\infty$ for fixed $k$
\cite[10.19.2, 10.47.5, 10.50.1 and 10.51.2]{DLMF}. Thus $D$ is symmetric
for the bilinear pairing. Also $D$ is bounded from $H^1(S)$ to $L^2(S)$
since the multiplier is $O_k(l+1)$.

For $q=q_j$, $u=u_j$ in Lemma~\ref{lem:pair} put $g=g_j=u|_S$, $f=f_j=\partial_\nu u-Dg$. By the trace theorem,
\begin{equation}\label{eq:fluxnorm}
 \norm f_{L^2(S)}\le C_k\norm u_{H^2(B_1)}.
\end{equation}
\begin{proof}[Proof of Lemma~\ref{lem:pair}]
Joining $u$ to the outgoing exterior solution with trace $g$ gives an
outgoing field whose source is $-f$ times surface measure on $S$, by integration by parts.
Consequently
\begin{equation}\label{eq:source}
 u(z)=\int_S G_q(z,y)f(y)\dd S_y,\qquad z\in\overline B_1 .
\end{equation}
Indeed, the integral is outgoing. Since $|z-y|^{-1}$ is locally integrable in $z$ uniformly for $y\in S$ and $W_q$ is locally bounded, testing \eqref{eq:green} against a smooth
compactly supported function and applying Fubini's theorem shows that it has the same source. Since $q=0$ near $S$, the function $f$ is smooth, so the integral is
continuous across $S$. It is locally square integrable by \eqref{eq:vol}, so it equals the joined field by
the uniqueness in Lemma~\ref{lem:analytic}(a).

For \eqref{eq:pair} we use Green's identity inside $B_1$, where the terms with $Dg_1,Dg_2$ cancel by
symmetry of $D$. Substituting \eqref{eq:source} on $S$ and using Lemma~\ref{lem:analytic}(d) gives
\[
 \int_{B_1}(q_1-q_2)u_1u_2\dd z
 =\int_S(g_1f_2-g_2f_1)\dd S
 =\int_{S\times S}(W_1-W_2)(x,y)f_1(x)f_2(y)\dd S_x\dd S_y .
\]
The free kernels cancel, so Cauchy--Schwarz and \eqref{eq:fluxnorm}
give \eqref{eq:pair}.
\end{proof}
\section{A finite matrix model and two interior shells}\label{sec:setup}
We develop the finite model for Lemma~\ref{lem:uniformshell}, which is deduced from Lemma~\ref{prop:matrix} in
Appendix~\ref{sec:necessity}. We join two opposite core potentials by a path of operators with parameter $\tau\in[0,1]$. Along this path we fix the
perturbation $v$ of the outer shell and vary the perturbation $w$ of the inner one to keep the change in $F$ exponentially small.

\subsection{A finite matrix approximation of \texorpdfstring{$W_q$}{Wq}}\label{ss:scales}
Vector norms are Euclidean and transposes are bilinear. A row $\mathsf R$ of $L^2$ functions
acts by $\mathsf Ra=\sum_ja_j\mathsf R_j$, with transpose $(\mathsf R\tp f)_j=\int \mathsf R_j(x)f(x)\dd x$.
The constants $c,C$ do not depend on $U$ and may also depend on the radii and
profiles fixed below and on the $C_\Xi$ of Section~\ref{ss:finish}.

\paragraph{Scales.}
For truncation degree $n$ take $m\ge1$ and $\vp\ge1$ depending on $n$. With $D_n=\max\{m^{1/4},\log n\}$
and $H_n=D_n(\log n)^2$ as in Section~\ref{ss:finish}, assume $\vp\to\infty$ and $\vp^8H_n\le n$, whence $2m\le n^4$ for large $n$, and set
\begin{gather*}
 l_0=\lfloor D_n\vp\rfloor,\qquad p_R=D_n\vp^2\log n,\qquad
 N=\lfloor D_n\vp^3\log n\rfloor,\qquad j_*=D_n\vp^4\log n,\\
 a_b=\lceil D_n\vp^5\log n\rceil,\qquad
 p_b=H_n\vp^6,\qquad J=\lfloor H_n\vp^7\rfloor.
\end{gather*}
Each term in either chain
\begin{equation}\label{b:chain}
 l_0\log n,\ \ p_R,\ \ N,\ \ j_*,\ \ a_b
 \qquad\text{and}\qquad
 a_b\log n,\ \ p_b,\ \ J,\ \ n
\end{equation}
is at most $2/\vp$ times its successor for large $n$, so that the factor $e^{-y}$ given by one term $y$ absorbs $e^{Cx}$ for the preceding term $x$.
Here $l_0$ bounds the low degrees in Lemma~\ref{lem:decay}, $e^{-p_R},e^{-p_b}$ will be the integrals of the small bumps
in the two shells introduced in Section~\ref{ss:core}, and $J$ is the azimuthal frequency of the core potential. In
Lemma~\ref{lem:inner}, $N$ is the order of a differential operator, $j_*$ a frequency threshold and $a_b$ an interpolation degree.
The outer and inner shell estimates incur losses of $e^{Cl_0\log n}$ and $e^{Ca_b\log n}$, respectively, in Lemmas~\ref{lem:trace} and~\ref{lem:inner}.
The powers of $\vp$ are removed in the proof of Lemma~\ref{lem:uniformshell}, where $\vp\to\infty$ along supposed counterexamples.
\paragraph{Regular waves.}
With $r_0$ from Section~\ref{sec:lower}, fix $R>0$ with
$2R<r_0$, $R<1$ and $4kR\le1$.
Write $\widehat x=x/|x|$ for $x\ne0$. Use real orthonormal spherical harmonics
$Y_{lm'}$ on the unit sphere $S$ of azimuthal orders $|m'|\le l$, spherical Bessel
functions $j_l,y_l$ and $\alpha_l(r)\ge0$ with $\alpha_l(r)^2=\int_0^r j_l(ku)^2u^2\dd u$.
\begin{lemma}\label{b:bessel}
For all integers $l\ge0$ and $0<x\le1/2$,
\[
 \tfrac56\,\frac{x^l}{(2l+1)!!}\le j_l(x)\le\frac{x^l}{(2l+1)!!},
 \qquad
 \tfrac67\,\frac{(2l-1)!!}{x^{l+1}}\le -y_l(x)\le\tfrac87\,\frac{(2l-1)!!}{x^{l+1}},
\]
with $(-1)!!=1$. Consequently, for $0<\varrho_1\le\varrho_2\le2R$,
\begin{equation}\label{b:radial}
 \tfrac56\le\alpha_l(\varrho_2)\,
  \frac{(2l+1)!!\sqrt{2l+3}}{k^l\varrho_2^{l+3/2}}\le1,
 \qquad
 \frac{\alpha_l(\varrho_1)}{\alpha_l(\varrho_2)}
 \le\tfrac65\Big(\frac{\varrho_1}{\varrho_2}\Big)^{l+3/2}.
\end{equation}
For $x,y\in\R^3$ with $|x|<|y|$,
\begin{equation}\label{b:addition}
 \Phi(x,y)=k\sum_{l\ge0}\sum_{|m'|\le l}
 j_l(k|x|)\bigl(-y_l(k|y|)+\ii j_l(k|y|)\bigr)
 Y_{lm'}(\widehat x)Y_{lm'}(\widehat y),
\end{equation}
and the series of the imaginary parts converges locally uniformly to
$\im\Phi(x,y)$ for all $x,y$, with $j_l(k|z|)Y_{lm'}(\widehat z)$ at $z=0$, for $z=x$ or $z=y$,
and $\im\Phi(x,x)=k/(4\pi)$ understood by continuity.
\end{lemma}
\begin{proof}
In \cite[10.53.1--2]{DLMF}, divide by
the leading terms. For $j_l$ the alternating series has decreasing terms
and first correction at most $x^2/6$. For $y_l$ the absolute
ratios are at most $x^2/2\le1/8$, giving error at most $1/7$.
Since $ku\le2kR\le1/2$ for $u\le2R$, integrating $j_l(ku)^2u^2$ gives \eqref{b:radial}. We use
\cite[10.60.1--2 and 14.30.9]{DLMF} for \eqref{b:addition}. The
bounds $|j_l(z)|\le e^{A^2/2}A^l/(2l+1)!!$ for $|z|\le A$ give locally
uniform convergence, so the identity for the imaginary parts extends.
\end{proof}

\paragraph{Finite model.}
Let $\Hs$ be the row of regular waves
$\alpha_l(R)^{-1}j_l(k|x|)Y_{lm'}(\widehat x)$, $l\le n$, orthonormal in $L^2(B_R)$
and ordered by degree $l_j$.
Let $\Vs$ be the real part of the operator $V$ of Section~\ref{sec:phase} with $\mathcal O=B_R$. To obtain a finite matrix,
we truncate the imaginary part of $V$ by \eqref{b:addition} and set
\[
 \Gs=\Vs+\ii\Hs\Om\Hs\tp,\qquad
 \Om=\operatorname{diag}(\Om_{l_j})_{j=1}^d,\quad\Om_l=k\alpha_l(R)^2 .
\]
By the first estimate in \eqref{b:radial} and $\log(2l+1)!!=l\log(l+1)+O(l+1)$,
\begin{equation}\label{b:omega}
 \Om_l=\exp\bigl(-2l\log(l+1)+O(l+1)\bigr).
\end{equation}
For $y\in\Gamma$ let $\bff(y)=\Hs\tp\phi_y$, with $\phi_y=\Phi(\cdot,y)$ on $B_R$.
For $K=K\tp$
on $L^2(B_R)$, real or complex, with $\norm\Gs_{\rm op}\norm K_{\rm op}<1$ set
\[
 \Tg(K)=K(I-\Gs K)^{-1},\qquad \mathsf T_n(K)=\Hs\tp\Tg(K)\Hs .
\]
Here $\Tg(K)=(I-K\Gs)^{-1}K$, so $\mathsf T_n(K)$ is symmetric.
\begin{lemma}\label{b:finite}
For every $n\ge1$ the map $y\mapsto\bff(y)$ is continuous on $\Gamma$ and
\begin{equation}\label{eq:incident}
 \sup_{y\in\Gamma}\bigl(\norm{\bff(y)}+
 2^n\norm{\phi_y-\Hs\bff(y)}_{L^2(B_R)}\bigr)\le C .
\end{equation}
There are $c_*,c_q>0$, independent of $n$, such that, for $q\in\K$ with
$\supp q\subset B_R$ and $\norm q_\infty\le c_q$,
\begin{equation}\label{eq:physical-end}
 \norm{W_q-\mathsf P_n\mathsf T_n(q)}_{L^\infty(\Gamma^2)}
 \le C e^{-c_*n},
\end{equation}
where $\mathsf P_n$ is as in Section~\ref{ss:finish} and $q$ on the right denotes multiplication by $q$.
\end{lemma}
\begin{proof}
As $y\mapsto\phi_y$ is continuous into the regular solutions
in $L^2(B_{2R})$, \eqref{eq:incident} follows by orthogonal projection.
Indeed restriction to $B_R$ multiplies norms by $O(2^{-n})$ on degrees $l>n$
by \eqref{b:radial}. For \eqref{eq:physical-end}, \eqref{b:addition} and \eqref{b:omega} give $\norm{V-\Gs}_{\rm op}=\sup_{l>n}\Om_l=O(e^{-cn\log n})$.
For small $c_q$ the inverses of $I-Vq$ and $I-\Gs q$ are uniformly bounded. Replacing $V$
by $\Gs$ and $\phi_x,\phi_y$ by their projections in
$W_q(x,y)=\phi_x\tp q(I-Vq)^{-1}\phi_y$ from \eqref{eq:vol}
changes it by $O(2^{-n})$ by the resolvent identity.
\end{proof}

\begin{lemma}\label{prop:matrix}
There are $c,C>0$ and, for each $0\le t<s$, $c_t>0$, depending only on
$\Gamma,K_*,k,M,s$, $C_\Xi$, the radii and profiles fixed in Sections~\ref{ss:scales} and~\ref{ss:core} and, for $c_t$, on $t$, with the following property.
Let $n\to\infty$ along a sequence of positive integers, and let
$m=m(n)\ge1$ and
$\vp=\vp(n)\ge1$ satisfy $\vp\to\infty$ and $\vp^8H_n\le n$, with the scales of
Section~\ref{ss:scales}.
For each $n$ let $\Xi_1,\ldots,\Xi_{2m}$ be complex symmetric
$d\times d$ matrices with $\norm{\Xi_j}\le C_\Xi$, and let $d,F$ be as in Section~\ref{ss:finish}. Then there is $n_0$,
which may depend on the sequences, such that for all $n\ge n_0$ in the
sequence there exist real potentials $q_\pm\in\K$
supported compactly in $B_R$, with $\norm{q_\pm}_\infty=o(1)$ and
\begin{equation}\label{eq:matrix-goal}
 \norm{F(q_+)-F(q_-)}_2\le C e^{-cn},\qquad
 \norm{q_+-q_-}_{H^t}\ge c_t J^{-(s-t)}
 \quad(0\le t<s).
\end{equation}
\end{lemma}

\subsection{The core path and the two shells}\label{ss:core}
Fix $0<b<R/100$, to separate the shells, and $0<r_c<b/20$, so that Lemma~\ref{b:waves}(b) applies to the core $B_{r_c}$.
As in Section~\ref{sec:lower}, take
$h=\gamma_cJ^{-s}\psi_c(\rho,z)\cos(J\varphi)$ with fixed nonzero real
$\psi_c\in C_c^\infty(\{\rho>0,\ \rho^2+z^2<r_c^2\})$ and fixed
$\gamma_c>0$ small enough that $\norm h_{H^s}\le M/2$.
On the core we interpolate in the variable $\Tv(p)=p(I-\Vs p)^{-1}$ and put
\[
 \Dc(\tau)=(1-\tau)\Tv(-h)+\tau\,\Tv(h),\qquad
 K_c(\tau)=\Dc(\tau)(I+\Vs\Dc(\tau))^{-1},
\]
so that $\partial_\tau\Dc$ is constant. Operators on balls inside $B_R$ are extended by zero. Let $\Pi_<$ project
orthogonally onto azimuthal orders $|m'|<J/2$ in $L^2(B_{r_c})$, any two of which differ by less than $J$, which gives \eqref{odd}. Write $\dot\Dc=\Tv(h)-\Tv(-h)$. We allow complex $\tau$ for Cauchy's estimates in Lemma~\ref{b:analytic}.
\begin{lemma}\label{b:path}
\textup{(a)} For large $n$ and complex $|\tau|\le2$ the operator $K_c(\tau)$ is
well defined, holomorphic in $\tau$, symmetric, and
$\norm{K_c(\tau)}_{\rm op}\le CJ^{-s}$. \textup{(b)} For the same $n$ and $|\tau|\le2$, $K_c(\tau)$ is real if $\tau$ is real, and
$K_c(0)$, $K_c(1)$ are multiplication by $-h$ and $h$. Moreover
\begin{equation}\label{b:Kdot}
 (I+\Vs\Dc)^{-1}=I-\Vs K_c,\qquad
 \partial_\tau K_c=(I-K_c\Vs)\,\dot\Dc\,(I-\Vs K_c),
\end{equation}
and
\begin{equation}\label{odd}
 \Pi_{<}\dot\Dc \Pi_{<}=0 .
\end{equation}
\end{lemma}
\begin{proof}
The Neumann series gives symmetry, holomorphy and the bound.
The first identity in \eqref{b:Kdot} follows by multiplication,
the second by differentiation. Thus $\Tv(K_c)=\Dc$, giving
the endpoints. For \eqref{odd}, conjugation by rotation through $\pi/J$ interchanges $\Tv(\pm h)$
and changes the sign of $\dot\Dc$, as $\Vs$ commutes with rotations. In the azimuthal Fourier
basis it multiplies the $(m',m'')$ block
by $e^{\ii(m'-m'')\pi/J}$. Hence $\dot\Dc$ couples only
orders differing by odd multiples of $J$.
\end{proof}

\paragraph{Shell perturbations.}
For the outer and inner radii $\varrho=R,b$
respectively, use the $H^s$ norm on
\[
 \mathcal H_\varrho=\{f\in H^s(\R^3;\R):\supp f\subset
   \{z:\big||z|-\varrho(1-2/n)\big|\le \varrho/n\}\}.
\]
Call this region the shell, where $(|z|/\varrho)^n\ge c$. Take maximal $n^{-10}$-separated nets on
\[
 S_R=R(1-2/n)S,\qquad S_R'=R(1-2/n-n^{-5})S,\qquad S_b=b(1-2/n)S .
\]
Each has at most $n^C$ points, all at distance at least $b/(2n)$ from the
boundary of its shell.
The two outer radii separate $j_l(kr)$ from $y_l(kr)$ in Lemma~\ref{steerlem}.
Fix radial $\chi\in C_c^\infty(B_1)$ with $\chi\ge0$, $\int\chi=1$,
and $\nu_0=1/(100(s+3))$, where any sufficiently small number depending on $s$ would do. Put $\mu_R=e^{-p_R}$, $\mu_b=e^{-p_b}$, and let $u_\varrho(z)$ be the sum of
$\mu_\varrho^{1-3\nu_0}\chi((z-z')/\mu_\varrho^{\nu_0})$
over all net points $z'$ in the shell. Replacing each bump by a point mass at its center $z'$ turns its integral against $\re\Phi(z,\cdot)$ into a multiple of $\cos(k|z-z'|)/|z-z'|$. Lemma~\ref{lem:poles} uses this singularity.
For large $n$ the bumps, each of integral $\mu_\varrho$, have disjoint supports,
as $\mu_\varrho^{\nu_0}=o(n^{-10})$, so $\norm{u_\varrho}_\infty\le C\mu_\varrho^{1-3\nu_0}$ and
$\norm{u_\varrho}_{H^s}\le n^C\mu_\varrho^{1-(s+3/2)\nu_0}$.
For $(v,w,Y)\in\mathcal H_R\times\mathcal H_b\times\mathrm{Sym}_d$
use multiplication by functions and put
\[
 K_b=K_c(\tau)+u_b+w+\Hs_b Y \Hs_b\tp,\qquad K=K_b+u_R+v,
\]
where $\mathrm{Sym}_p$ is the space of real symmetric $p\times p$ matrices and $\Hs_b$ is the
restriction of $\Hs$ to $B_b$ with $\alpha_l(b)$ in place of $\alpha_l(R)$. On $B_R$ we extend $\Hs_b$ by zero.
Write $F(\tau,v,w,Y)=F(K)$, defined with $\mathsf T_n(K)$.
We set $Y=0$ on the final path and introduce $Y$ only for $D_YF$, which determines the matrix $P(\ccf)$ introduced in Section~\ref{ss:transmission} up to an exponentially small error.
We take partial Fr\'echet derivatives, identifying
$\mathrm{Sym}_d$ with its dual.

\begin{lemma}\label{b:analytic}
There are $\varrho_*\in(0,1]$ and $C$ such that for large $n$ the
following holds. Let $\Pset^{\C}$ be the set of $(\tau,v,w,Y)$ with
$\tau\in\C$, $|\tau|<2$, and with $v,w,Y$ in the complexifications of
$\mathcal H_R$, $\mathcal H_b$, $\mathrm{Sym}_d$ of norms less than
$\varrho_*$. Then $(\tau,v,w,Y)\mapsto\mathsf T_n(K)$ is holomorphic on
$\Pset^{\C}$, and
each $F_j$ extends to a holomorphic function on $\Pset^{\C}$ that is real
at real points. At every point of $\Pset^{\C}$ with $v,w,Y$
of norm at most $\varrho_*/2$ and $|\tau|\le3/2$,
the derivatives $\partial_\tau F_j$,
$D_wF_j$, $D_YF_j$ and their first two derivatives in $\tau$ and in
directions of unit norm are bounded by $Cn$ in the dual norms.
\end{lemma}
\begin{proof}
By Sobolev embedding and Lemma~\ref{b:path}(a),
$\norm K_{\rm op}\le o(1)+C\varrho_*$. Since
$\norm\Gs_{\rm op}\le C$ and $\Hs$ is isometric, the Neumann series
gives the first claim and $\norm{\mathsf T_n(K)}_{\rm op}\le1$ for small $\varrho_*$. Put
$g=\tr(\Xi_j\mathsf T_n(K))$. Then $|g|\le C_\Xi\sqrt d$.
Apply Cauchy's estimates on complex lines to the holomorphic extension
$(g(\mathbf p)+\overline{g(\bar{\mathbf p})})/2$, $\mathbf p\in\Pset^{\C}$, of $F_j$ to obtain the bounds $Cn$, since $\sqrt d=n+1$.
\end{proof}
\subsection{The row \texorpdfstring{$\Us$}{U} on \texorpdfstring{$B_b$}{Bb}}\label{ss:transmission}
Let $\Pset=[0,1]\times\mathbb B_v\times\mathbb B_w\times\mathbb B_Y$ with the closed balls about zero in $\mathcal H_R,\mathcal H_b,\mathrm{Sym}_d$ of radii
$R_v=\mu_R^2$, $R_w=\mu_b^{2s+7}$ and $R_Y=R_w^2$, so that $v,w$ are negligible against the bumps, $2R_w/\mu_R\le\mu_b^{2s+6}$ as needed in Lemma~\ref{lem:inner}, and $R_Y/R_w\to0$.

We estimate the derivatives of $F$ in $w,Y,\tau$ by means of one matrix $P$. In a real neighborhood of $\Pset$ let $\Us=(I-\Vs K)^{-1}\Hs$ be the row of total fields for the real kernel, and put
$\Zs=(I-\ii\Om\Hs\tp K\Us)^{-1}$, correcting for the imaginary part of $\Gs$. Since $(I-\Gs K)\Us=\Hs\Zs^{-1}$, we have
\begin{equation}\label{b:UZ}
 (I-\Gs K)^{-1}\Hs=\Us{}\Zs .
\end{equation}
For $\ccf\in\R^{2m}$, to be paired with $F$, write $\Xi(\ccf)=\sum_j c_j\Xi_j$ and
$\Cs=\Zs\Xi(\ccf)\Zs\tp=\Cs_1+\ii\Cs_2$ with real symmetric $\Cs_1,\Cs_2$.
For real symmetric variations $f$, differentiating the resolvent gives
\begin{equation}\label{b:dF}
 d\mathsf T_n(K)[f]=\Zs\tp\Us{}\tp f\Us{}\Zs,
 \qquad
 \ccf\cdot dF[f]=\tr(\Cs_1\Us{}\tp f\Us{}) .
\end{equation}
Let $\Us^{\rm in}=\Hs+\Vs(u_R+v)\Us$ be the row of waves entering $B_b$ from outside. It solves $(\Delta+k^2)\Us^{\rm in}=0$ in
$B_{R/2}$ and equals $(I-\Vs K_b)\Us$ on $B_b$. Put $\Us_b=(I-\Vs K_b)^{-1}\Hs_b$ and call $\Ss=\Hs_b\tp\Us^{\rm in}$ the transmission matrix.
With the tail $\Us^{\rm tl}=\Us^{\rm in}|_{B_b}-\Hs_b\Ss$ in degrees above $n$ and
$\ctl=\tfrac12\log(R/(2b))$, so that $e^{-2\ctl}=2b/R$, we have
\begin{equation}\label{b:split}
 \Us{}|_{B_b}=\Us{}_b\Ss{}+(I-\Vs K_b)^{-1}\Us{}^{\rm tl} .
\end{equation}
Put $P=P(\ccf)=\Ss\Cs_1\Ss\tp$ and $\mathsf L_b=\Hs_b\tp\Us_b$. Up to the tail, $\Cs_1$ enters \eqref{b:dF} on $B_b$ only through $P$.
A row has the Hilbert--Schmidt norm $\norm{\mathsf R}_{\rm HS}=(\sum_j\norm{\mathsf R_j}_{L^2}^2)^{1/2}$. In Lemma~\ref{b:trans}(iii) the dot stands for the function $f\in\mathcal H_b$ on which the functional acts. Part (iv) is used in Lemma~\ref{lem:decay}.
\begin{lemma}\label{b:trans}
For large $n$ the following holds at every point $(\tau,v,w,Y)$ with
$0\le\tau\le1$ and $\norm v_{H^s},\norm w_{H^s},\norm Y\le n^{-1}$, in
particular on $\Pset$.
\begin{enumerate}
\item[\textup{(i)}] $\norm{\Us}_{\rm op}\le2$,
$\Zs=I+o(1)$ and $\mathsf L_b=I+o(1)$ in operator norm, and the $j$th row of $\Ss$ has norm at most
$Cn\,e^{-2\ctl l_j}$. The first two $v$-derivatives of $\Zs$ in directions of
unit norm in $\mathcal H_R$ have operator norm $O(1)$, and those of
$\Ss$ satisfy the same row bound up to a constant.
\item[\textup{(ii)}] For every $\ccf\in\R^{2m}$,
\begin{equation}\label{Y}
 (D_Y F)\tp {\ccf}=\mathsf L_b P \mathsf L_b\tp+\mathsf E_Y,\qquad
 \norm{\mathsf E_Y}\le e^{-\ctl n}\norm{{\ccf}} .
\end{equation}
\item[\textup{(iii)}] For every $\ccf\in\R^{2m}$,
\[
 \Bigl\|(D_wF)\tp\ccf-\int(\cdot)(z)\,\Us_b(z)P\Us_b(z)\tp\dd z\Bigr\|_{\mathcal H_b^*}
 +\bigl|\ccf\cdot\partial_\tau F-\tr\bigl(P\,\Us_b\tp(\partial_\tau K_c)\Us_b\bigr)\bigr|
 \le e^{-\ctl n}\norm\ccf .
\]
\item[\textup{(iv)}] Let $f\in\mathcal H_R$ have unit norm, let
$\sigma\mapsto\ccf(\sigma)\in\R^{2m}$ be $C^2$ near $\sigma=0$, and evaluate
\eqref{Y} at $(\tau,v+\sigma f,w,Y)$ with $\ccf=\ccf(\sigma)$.
Then $\norm{\partial_\sigma^j\mathsf E_Y(0)}\le
e^{-\ctl n}\max_{i\le j}\norm{\ccf^{(i)}(0)}$ for $j=1,2$.
\end{enumerate}
\end{lemma}
\begin{proof}
Since $\norm K_{\rm op}=o(1)$ the Neumann series gives the first
three bounds. By Sobolev embedding, $\Us$ and $\Zs$ are uniformly bounded at $v+\sigma f$ for unit $f$ and $\sigma$ in a fixed small complex
disk, and $\Us^{\rm in}$ has bounded
column norms on $B_{R/2}$. By \eqref{b:radial}, restriction to $B_b$ multiplies degree $l$ by at most
$C(2b/R)^{l+3/2}$.
Summing over $d$ columns and applying Cauchy's estimates in $\sigma$ proves (i). The same argument gives
$\norm{\Us^{\rm tl}}_{\rm HS}\le e^{-3\ctl n/2}$ and, for the first two $v$-derivatives in unit directions
in $\mathcal H_R$, the same bound up to a constant for $\Us^{\rm tl}$ and the bound $O(1)$ for $\Us$.

For (ii)--(iv), let $T=T\tp$ be real on $L^2(B_b)$.
By \eqref{b:split} and the second identity in \eqref{b:dF},
\[
 \ccf\cdot DF(K)[T]=\tr(P\Us_b\tp T\Us_b)+
 O(n^3e^{-3\ctl n/2}\norm\ccf\,\norm T_{\rm op}).
\]
Each omitted trace pairs a tail of Hilbert--Schmidt norm
$O(e^{-3\ctl n/2})$ with a row of norm $O(n)$ and
$\norm{\Cs_1}\le Cn^2\norm\ccf$. The same bounds hold for the $j$th $v$-derivative, $j\le2$, with $\max_{i\le j}\norm{\ccf^{(i)}(0)}$
in place of $\norm\ccf$. By duality, $T=\Hs_bY'\Hs_b\tp$ with $Y'\in\mathrm{Sym}_d$ gives
(ii) and (iv). Multiplication by $f\in\mathcal H_b$ and
$T=\partial_\tau K_c$ give (iii), by Sobolev embedding and \eqref{b:Kdot}.
\end{proof}
\subsection{Recovering a kernel from its diagonal}\label{ss:tests}
By \eqref{b:dF} a function $f$ is tested only against the diagonal of the kernel $\Us\Cs_1\Us\tp$. Lemma~\ref{lem:poles}
bounds such a kernel near the net points, and Lemma~\ref{lem:trace} its coefficient
matrix. We use polynomial interpolation on shrinking intervals.
\begin{lemma}\label{b:lagrange}
Let $0<a_0\le r'<\varrho$, let $I_0\subset[-a_0,a_0]$ be an interval of length
$h_0>0$, and let $a\ge1$ be an integer. If $g$ is holomorphic with $|g|\le E$ in
$|\zeta|<\varrho$ and $|g|\le\epsilon$ on $I_0$, then
\[
 \sup_{|\zeta|\le r'}|g(\zeta)|\le
 \epsilon\Big(\frac{2e(r'+a_0)}{h_0}\Big)^{a}
 +E\,\frac{\varrho}{\varrho-r'}\Big(\frac{r'+a_0}{\varrho-a_0}\Big)^{a+1}.
\]
\end{lemma}
\begin{proof}
At the $a+1$ equally spaced nodes $x_i$ including the endpoints, the
sum of the absolute Lagrange weights is at most
$[a(r'+a_0)/h_0]^a\sum_{i=0}^a1/(i!(a-i)!)\le[2e(r'+a_0)/h_0]^a$.
For the remainder apply Cauchy's formula on positively oriented circles
$|\eta|=\varrho''$ with $r'<\varrho''<\varrho$, with the extra factor
$\prod_i(\zeta-x_i)/(\eta-x_i)$ in the integrand, where $\eta$ is the
integration variable. Letting $\varrho''\uparrow\varrho$ gives the second term.
\end{proof}

On $\varrho S$ we use angular normal coordinates
$z(\theta)=z_0\cos t+\varrho(\theta_1e_1+\theta_2e_2)\sin(t)/t$
with orthonormal tangent frame at $z_0$ and
$t^2=\theta_1^2+\theta_2^2$, where $\sin(t)/t=1$ at $t=0$.
This map is entire, with $|z-z_0|\le C\varrho|\theta|$ for $|\theta|\le1$.
Lines through zero parametrize great circles.
We use patches of size $\rn=n^{-3}$, so that $n^2n^{-10}/\rn\to0$.
\begin{lemma}\label{b:net}
On one of the spheres $S_R,S_R',S_b$ take normal coordinates centered at
any of its points, let $Q$ be a coordinate square of side between $c\rn$ and
$\rn$, $0<c<1$, centered at the origin, and let $\mathcal G_Q$ be the set of
net points in $Q$. For large $n$,
if $g$ is holomorphic and bounded by $E$ on the concentric complex polydisk of radius
$\varrho'\ge2\rn$, then for every integer $0\le a\le n$
\begin{equation}\label{eq:grid}
 \sup_Q|g|\le 2\max_{\mathcal G_Q}|g|+
 C E\,(\rn/\varrho')^{a+1}.
\end{equation}
\end{lemma}
\begin{proof}
Every polynomial $f$ of degree at most $a\le n$ in each coordinate satisfies
\begin{equation}\label{eq:net}
 \sup_Q|f|\le 2\max_{\mathcal G_Q}|f| .
\end{equation}
Indeed, the charts are uniformly bi-Lipschitz, so maximality gives mesh
$Cn^{-10}$ in $Q$, after moving inward by this amount near its edges.
By Markov's inequality the error at a maximizer is at most
$Ca^2n^{-10}\rn^{-1}\sup_Q|f|\le\tfrac12\sup_Q|f|$.
Applying \eqref{eq:net} to the Taylor polynomial of $g$ of degree $a$ in
each variable, with error $O(E(\rn/\varrho')^{a+1})$ by
Cauchy's estimates, we get \eqref{eq:grid}.
\end{proof}
We call
$\{x+\ii y:x,y\in\R^3,\ \varrho/2\le|x|\le3\varrho/2,\ |y|<\varrho/10\}$
the collar of the shell of radius $\varrho$.
\begin{lemma}\label{b:waves}
\textup{(a)} Every column $\Hs_j$ of $\Hs$ and $\Hs_{b,j}$ of $\Hs_b$ extends to an entire function on
$\C^3$. If
$z_0\in\R^3$, $z\in\C^3$, $|z_0|\le\varrho\in\{R,b\}$ and $|z-z_0|\le\varrho'\le\varrho/4$, then
$|\Hs_j(z)|$, respectively $|\Hs_{b,j}(z)|$, is at most $Cn^2e^{2l_j\varrho'/\varrho}$.

\textup{(b)} Let $\varrho\in\{R,b\}$ and let $\psi\in L^2(\R^3)$ be
supported in $B_{\varrho/10}$. Then $\Vs\psi$ extends holomorphically, with modulus at most
$C\norm\psi_{L^2}$, to the
collar of the shell of radius $\varrho$. If $\mathsf k$ is a bounded operator on
$L^2(B_{\varrho/10})$, the kernel of $\Vs\mathsf k\Vs$ is
holomorphic in $z,z'$ in the collar and bounded by
$C\norm{\mathsf k}_{\rm op}$.
\end{lemma}
\begin{proof}
For (a), factor $j_l(kr)Y_{lm'}(\widehat x)$, $r=|x|$, into the solid harmonic and
$j_l(kr)r^{-l}$, entire in $r^2=z\cdot z$ and bounded by
$k^le^{k^2|r^2|/2}/(2l+1)!!$ by its series.
In orthonormal coordinates $z_1,z_2$ of a real plane containing $x,y\in\R^3$ the solid harmonic at $x+\ii y$ is a sum of
$(z_1+\ii z_2)^i(z_1-\ii z_2)^{l-i}$, $0\le i\le l$.
Its coefficients are Fourier coefficients on the unit circle, bounded
by $\sup_S|Y_{lm'}|\le\sqrt{(2l+1)/(4\pi)}$. Each linear factor has
modulus at most $|x|+|y|$. By \eqref{b:radial}, for $|x|+|y|\le2R$,
\[
 |\Hs_j(x+\ii y)|\le Cn^2\Big(\frac{|x|+|y|}{R}\Big)^{l_j},
\]
and the same holds for $\Hs_b$ with $b$ in place of $R$. This gives (a).
For (b), $\re((z-y')\cdot(z-y'))\ge(0.4^2-0.1^2)\varrho^2$ in the collar
for $|y'|\le\varrho/10$. Thus the kernel $\re\Phi(z,y')$, continued with the
principal square root, is bounded and holomorphic in the collar as a function of
$z$ valued in $L^2(B_{\varrho/10})$. Pairing it with $\psi$, or with $\mathsf k$ applied to the kernel at $z'$, gives both estimates.
\end{proof}

In our applications of the next lemma $g_0$ will be the diagonal of a kernel, $\mathfrak C$ twice this kernel, $\mathfrak r$ a smooth correction
and $g_{\rm err}$ an error of second order in the bumps.
\begin{lemma}\label{lem:poles}
Fix $C_1\ge1$ and $\varrho_1>0$. There is $n_0$, depending only on
$C_1,\varrho_1,s,k,R,b$ and $\chi$, such that the following holds for $n\ge n_0$.
Let $(\varrho,\mu,u)$ be $(R,\mu_R,u_R)$ with the two outer nets, or
$(b,\mu_b,u_b)$ with the inner net.
Let $\mathcal O_n\subset\C^3$ be the
union of the disjoint complex balls of radius $n^{-10}/4$ about the net points. Let
$g_{\rm sh}$ be a bounded real measurable function on the shell which,
at the real points of $\mathcal O_n$, has the form
\[
 g_{\rm sh}(z)=g_0(z)+\int u(z')
 \Bigl(\frac{\cos(k|z-z'|)}{4\pi|z-z'|}\,\mathfrak C(z,z')
                       +\mathfrak r(z,z')\Bigr)\dd z'+g_{\rm err}(z),
\]
and assume:
\begin{enumerate}
\item[\textup{(i)}] $g_0$ is holomorphic on $\mathcal O_n$, and
$\mathfrak C,\mathfrak r$ are holomorphic on $\mathcal O_n\times\mathcal O_n$;
these functions and their first derivatives are bounded by $C_1n^{C_1}$;
\item[\textup{(ii)}] for each net point $z'$ and each $\omega\in S$ the function
$\zeta\mapsto\mathfrak C(z'+\zeta\omega,z')$ extends holomorphically to
$|\zeta|<\varrho_1$, with modulus at most $C_1n^{C_1}e^{C_1n|\zeta|}$;
\item[\textup{(iii)}] $|g_{\rm err}|\le C_1n^{C_1}\mu^{2-6\nu_0}$ at the real
points of $\mathcal O_n$.
\end{enumerate}
If $\norm{g_{\rm sh}}_{\mathcal H_\varrho^*}\le\mu^{2s+6}$, where
$g_{\rm sh}$ acts on $\mathcal H_\varrho$ by $f\mapsto\int fg_{\rm sh}$, then
\begin{equation}\label{pole}
|\mathfrak C(z'+\zeta\omega,z')|\le \mu^{\nu_0/60}\qquad
(z'\text{ a net point},\ \omega\in S,\ \zeta\in\R,\ |\zeta|\le10\rn).
\end{equation}
\end{lemma}
\begin{proof}
Put $p=\log(1/\mu)$. Since $\vp\ge1$ and $D_n\ge\log n$, we have $p\ge(\log n)^2$.
Fix a net point $z'$, a unit direction $\omega$, and put
$z=z'+\zeta\omega$ and $r_n=n^{-20}$, so that $\mu^{\nu_0}\ll r_n\ll n^{-10}$.
For real $r_n\le|\zeta|\le2r_n$ we test $g_{\rm sh}$ against the unit-mass rescaling of
$\chi$ of radius $\mu^2$ about $z$. Its $H^s$ norm is $O(\mu^{-2s-3})$,
so this average of $g_{\rm sh}$ is $O(\mu^3)$. On the test support the distance to every
source bump exceeds $r_n/2$. By (i), the smooth terms are $n^C$-Lipschitz on the test support and the kernels
are $n^C$-Lipschitz on its product with each source support. Replacing the test and source
bumps by atoms of the same masses therefore gives an error
$n^C(\mu^2+\mu^{1+\nu_0})$. Including (iii), the total error is
at most $\mu^{1+\nu_0/2}$, since $2-6\nu_0>1+\nu_0/2$ and
$n^C=\mu^{-o(1)}$.

To bound $\mathfrak C$, write the resulting expression as
$\psi_{\rm reg}(\zeta)+\mu\cos(k\zeta)\mathfrak C(z,z')/(4\pi|\zeta|)$.
The remainder $\psi_{\rm reg}$ is holomorphic and bounded by $n^C$ for
$|\zeta|<n^{-10}/4$, since the squared distances to other net points
change by at most $9/16$ of their initial values, so that their
principal roots are holomorphic.
Thus $\mu\cos(k\zeta)\mathfrak C(z,z')\pm4\pi\zeta\psi_{\rm reg}(\zeta)$
are respectively bounded by $\mu^{1+\nu_0/2}$ on $\pm[r_n,2r_n]$.
Lemma~\ref{b:lagrange} with $a_0=r'=2r_n$ and
$a=\lceil p/\log n\rceil$ bounds each for $|\zeta|\le2r_n$ by
$(8e)^a\mu^{1+\nu_0/2}+n^C(Cn^{-10})^{a+1}\le\mu^{1+\nu_0/3}$.
Adding them cancels $\psi_{\rm reg}$, giving $|\mathfrak C(z,z')|\le2\mu^{\nu_0/3}$ for these $\zeta$.
At radius $1/n$ the bound is $n^C$ by (ii). Hadamard's three-circles
theorem with radii $2r_n$, $10\rn$ and $1/n$ carries the bound from $|\zeta|\le2r_n$ to $|\zeta|\le10\rn$. The weight of the inner
bound is $\log(n^2/10)/\log(n^{19}/2)\to2/19$ as $n\to\infty$, while the outer bound
$n^C$ is $\mu^{-o(1)}$. This gives \eqref{pole}, since
$\tfrac{\nu_0}3\cdot\tfrac2{19}>\tfrac{\nu_0}{60}$, where any number above $57/2$ could replace $60$.
\end{proof}
For Lemma~\ref{lem:trace} let $\Sigma_R=S_R\cup S_R'$ and, for a function $\phi$ on $\Sigma_R$, put
\[
 \norm\phi_{\Sigma_R}^2=\int_S|\phi(R(1-2/n)\omega)|^2\dd\omega
 +\int_S|\phi(R(1-2/n-n^{-5})\omega)|^2\dd\omega .
\]
A \emph{pair of caps} of angular radius $\vartheta$ about a direction
$\omega_0\in S$ is the set of $z\in\Sigma_R$ with $\widehat z\cdot\omega_0\ge\cos\vartheta$.

\begin{lemma}\label{lem:trace}
Fix $C_1\ge1$ and $\varrho_0>0$. There are $C_2>0$ and $n_0$, depending
only on $C_1,\varrho_0,R$, such that the following holds for
$n\ge n_0$ and every $E$ with $n\le E\le e^{n/C_2}$. Let
$\xi_1,\ldots,\xi_p$, $p\le C_1n^{C_1}$, be real continuous functions on
$\Sigma_R$, let $\bft(z)=(\xi_1(z),\ldots,\xi_p(z))$, and let
$\mathcal I\subset\{1,\ldots,p\}$. Assume that
\begin{enumerate}
\item[\textup{(i)}] $E^{-1}|\mathbf a|\le\norm{\bft\,\mathbf a}_{\Sigma_R}\le E|\mathbf a|$
for all $\mathbf a\in\R^p$;
\item[\textup{(ii)}] for $i\in\mathcal I$ and every $z_0\in\Sigma_R$, in
normal coordinates on the sphere through $z_0$ centered at $z_0$,
$\xi_i$ extends holomorphically to the complex polydisk of radius $\varrho_0$, with
modulus at most $E$.
\end{enumerate}
Let $\mathsf N\in\mathrm{Sym}_p$ satisfy $\mathsf N_{ij}=0$ whenever
$i,j\notin\mathcal I$. Let $\epsilon$ be the supremum of $|\bft(z)\mathsf N\bft(z')\tp|$ over
$z'$ in an outer net and $z\in\Sigma_R$ with $|z-z'|\le10\rn$. Then
$\epsilon\ge E^{-C_2\log n}\norm{\mathsf N}$.
\end{lemma}
Condition (ii) is not imposed for $i\notin\mathcal I$, since for some of the functions in Lemma~\ref{steerlem} we have no such bound. Such functions need not be
recovered from their values at net points, since in the definition of $\epsilon$ only $z'$ is restricted to a net and $z$ takes all values near $z'$.
Write $\bft=(\bft_1,\bft_2)$ with $\xi_i$, $i\in\mathcal I$, first, and split $\mathsf N$ into the corresponding blocks.
\begin{proof}
We may assume $\mathcal I\ne\emptyset$.

\textit{Step 1.} We prove that on any pair of caps of radius $\rn/20$ the matrix of rows $\bft_1(z)$ at
the net points has a left inverse of operator norm at most $n^{4a}$,
$a=\lceil C_3\log E\rceil$, for a fixed large $C_3$, so that decay in $a$ offsets the powers of $E$.
Indeed, otherwise some unit vector $x$ gives $\phi=\bft_1x$ bounded by
$n^{-4a}$ at those points and by $\sqrt p E$ on the complex charts.
Apply \eqref{eq:grid} on an inscribed square of side $c\rn$ in each cap,
then Lemma~\ref{b:lagrange} along each great circle through its center,
from $[-c\rn/2,c\rn/2]$ to $[-r,r]$ with analytic radius $\varrho_0/2$.
For small fixed $r$ the bound is
\[
 (2n^{-4a}+C\sqrt p E(\rn/\varrho_0)^{a+1})(Cr/\rn)^a
 +C\sqrt p E(4r/\varrho_0)^{a+1}\le 2e^{-a}.
\]
Here, since $\rn=n^{-3}$ and $a\ge C_3\log E$, it suffices to choose $r$ so small that $Cr/\varrho_0\le e^{-2}$, then $C_3$
large, and finally $C_2\ge2C_3$, so $a\le n$. Recentring charts gives the bound $\sqrt p E$ in a fixed complex strip along the whole circle. Lemma~\ref{lem:prop}, applied on
$[-\pi,\pi]$ with $I_0=[-r,r]$, therefore gives
$\sup_{\Sigma_R}|\phi|\le n^CEe^{-\beta a}$ with $\beta>0$ depending only on
$r$ and $\varrho_0$. By (i) and $n\le E$ this yields
$E^{-1}\le E^{C-\beta C_3}$ for another constant $C$, which is false if
$\beta C_3>C+1$.

\textit{Step 2.} To bound $\mathsf N$ by $\epsilon$, set $A=\bft_1\mathsf N_{11}/2+\bft_2\mathsf N_{21}$. Since $\mathsf N_{22}=0$, we have
$\bft(z)\mathsf N\bft(z')\tp=A(z)\bft_1(z')\tp+\bft_1(z)A(z')\tp$. For a pair $\kappa$ of caps of
radius $\rn$ let $A_\kappa,B_\kappa$ be the matrices with rows $A(z),\bft_1(z)$, $z$ running over the net points
in $\kappa$, and $L_\kappa$ a left inverse of $B_\kappa$ of operator norm at most $n^{4a}$,
given by Step~1 on the concentric caps of radius $\rn/20$.
The diameter of $\kappa$ is below $3\rn$, so multiplying the sampled
kernel in its second variable by $L_\kappa\tp$ gives
\[
 |A(z)-\bft_1(z)D_\kappa|\le n^{C+4a}\epsilon,\qquad
 D_\kappa=-(L_\kappa A_\kappa)\tp,\qquad z\in\kappa .
\]
If the centers of $\kappa$ and $\kappa'$ differ by at most $\rn/4$ in angle, the overlap contains
a pair of radius $\rn/20$. Applying its left inverse to $\bft_1(D_\kappa-D_{\kappa'})$
bounds $\norm{D_\kappa-D_{\kappa'}}$ by $n^{C+8a}\epsilon$.
Chains of length $O(n^3)$ reach any cap, so one such matrix $D$
gives $\sup|A-\bft_1D|\le n^{C+8a}E\epsilon$ by (ii). By (i), columnwise,
$\norm{\mathsf N_{11}/2-D}+\norm{\mathsf N_{21}}
 \le n^{C+8a}E^2\epsilon$.
For the fixed pair $\kappa$, $D+D\tp=-L_\kappa(A_\kappa B_\kappa\tp+B_\kappa A_\kappa\tp)L_\kappa\tp$ has norm
$\le n^{C+8a}\epsilon$. Taking symmetric parts and enlarging $C_2$ proves the claim, since
$\mathsf N_{22}=0$, $n^{4a}\le E^{5C_3\log n}$ and $E\ge n$.
\end{proof}
\subsection{Control of the outer variation}\label{ss:steering}
We now vary the outer potential $v$ and determine which variations of
the low rows of the transmission matrix can be produced with controlled
norm. In the proof of Lemma~\ref{lem:decay} these variations isolate the values $a\tp P(\ccf)a$, $a\in\R^d$. Fix a point of $\Pset$. Let $\Hs_b^{\rm lo}$ be the row of the
first $d_0=(l_0+1)^2$ columns of $\Hs_b$, those of degree at most $l_0$, extended
by zero outside $B_b$. Put
$\Qs_b=(I-K_b\Vs)\Hs_b^{\rm lo}$ and $\Vs_{K'}=(I-\Vs K')^{-1}\Vs$ for $K'\in\{K,K_b,K_c(\tau)\}$.
Then $\Vs_{K_b}\Qs_b=\Vs\Hs_b^{\rm lo}$. Splitting $\Zs\Om$ into real and imaginary parts, define the real
$d\times d_0$ matrix $\mathsf B$ and the row $\Theta$ of $d_0$
real functions on $B_R$ by
\begin{equation}\label{b:BTheta}
 \mathsf B=\re(\Zs\Om)\,\Us{}\tp\Qs_b,\qquad
 \Theta=\Vs_K\Qs_b-\Us\,\im(\Zs\Om)\,\Us\tp\Qs_b .
\end{equation}
To avoid derivatives of $\Zs$ in the proof of \eqref{two}, for $v'\in\mathcal H_R$ near $v$ we fix $\Zs$ and the other variables
and let
\[
 \widetilde\Ss(v')=\Hs_b\tp(I-\Vs K_b)(I-\Gs K(v'))^{-1}\Hs\,\Zs^{-1},
\]
where $K(v')=K_b+u_R+v'$ and the result of $(I-\Gs K(v'))^{-1}\Hs$ is
restricted to $B_b$. Denote by $\mathcal X(v')$ the first $d_0$ rows
of $\widetilde\Ss(v')$ and by $X=\mathcal X(v)$ the first $d_0$ rows of $\Ss$.
For $f\in\mathcal H_R$ write $\dot{\mathcal X}[f]$ for the derivative of $\mathcal X$ at $v$ along
$f$, and put $\cJ_1f=\int f(z)\Theta(z)\tp\Us(z)\dd z\in\R^{d_0\times d}$ and
$\cJ_2f=\int f(z)\Us(z)\tp\Us(z)\dd z\in\mathrm{Sym}_d$. By the proof of Lemma~\ref{b:steer}, the row
$(I-\Gs K)^{-1}\Gs\Qs_b=\Theta+\ii\Us\mathsf B$ determines $\dot{\mathcal X}[f]$.
\begin{lemma}\label{b:steer}
\textup{(a)} $\widetilde\Ss(v')=\Ss(v')\Zs(v')\Zs^{-1}$, where
$\Ss(v')$ and $\Zs(v')$ are the matrices of Section~\ref{ss:transmission}
evaluated at $v'$. In particular $\widetilde\Ss(v)=\Ss$, and the derivatives of
$\widetilde\Ss$ of order at most two at $v$, in directions of unit norm
in $\mathcal H_R$, have norm at most $Cn$.

\textup{(b)} For $f\in\mathcal H_R$,
\begin{equation}\label{steer}
 \dot{\mathcal X}[f]=\int f(z)\,[\Theta(z)+\ii \Us{}(z)\mathsf B]\tp \Us{}(z)\dd z
 =\cJ_1f+\ii \mathsf B\tp\cJ_2f .
\end{equation}
\end{lemma}
\begin{proof}
For (a) use \eqref{b:UZ} at $v'$ and
$\Hs_b\tp(I-\Vs K_b)\Us(v')=\Ss(v')$, then Lemma~\ref{b:trans}(i).
For (b), put $\mathsf R_{\Gs}=(I-\Gs K)^{-1}\Gs$. This equals $\Gs(I-K\Gs)^{-1}$, so it is symmetric, and
\[
 \mathsf R_{\Gs}-\Vs_K
 =(I-\Gs K)^{-1}(\Gs-\Vs)(I-K\Vs)^{-1}
 =\ii\Us\Zs\Om\Us\tp
\]
by $\Gs-\Vs=\ii\Hs\Om\Hs\tp$ and \eqref{b:UZ}. Splitting $\Zs\Om$ into real and imaginary parts, we have $\mathsf R_{\Gs}\Qs_b=\Theta+\ii\,\Us \mathsf B$ by \eqref{b:BTheta}.
Differentiating $\widetilde\Ss(v')$ gives $\dot{\mathcal X}[f]=\Qs_b\tp\mathsf R_{\Gs}f\Us$,
so (b) follows by symmetry.
\end{proof}
Let $\mathsf p$ be the orthogonal projection of $\R^d$ onto
$\mathcal B=\operatorname{ran}\mathsf B$, and let
$\Pi_{\mathcal B}Z_0=Z_0-(I-\mathsf p)Z_0(I-\mathsf p)$ for $Z_0\in\mathrm{Sym}_d$.
Thus $\Pi_{\mathcal B}$ is the orthogonal projection that removes the
block of $Z_0$ on $\mathcal B^\perp$. To prescribe a real value of
$\dot{\mathcal X}[f]$ in \eqref{steer}, we prescribe $\cJ_1f$ and impose $\mathsf B\tp\cJ_2f=0$. Since
$\mathsf B\tp\cJ_2f=\mathsf B\tp\Pi_{\mathcal B}\cJ_2f$, we define the map
\[
 \cJ:\mathcal H_R\to\R^{d_0\times d}\oplus\operatorname{ran}\Pi_{\mathcal B},
 \qquad \cJ f=\bigl(\cJ_1f,\ \Pi_{\mathcal B}\cJ_2f\bigr),
\]
with the Frobenius norm on the target. Put $\bft=[\Us,\Theta]$, which determines $\cJ_1$ and $\cJ_2$, and $h_R=u_R+v$. To expand $\bft$ in powers of $h_R$, put
$\Us_0=(I-\Vs K_b)^{-1}\Hs$ and
\[
 \mathsf M_*=-\im(\Zs\Om)\Us\tp\Qs_b,\qquad
 \bft_*=[\Us_0,\Vs\Hs_b^{\rm lo}+\Us_0\mathsf M_*].
\]
Then $\bft=\bft_*+\Vs_{K_b}h_R\bft$, as shown in Step~2 of the proof of Lemma~\ref{steerlem}.
If $\mathsf B$ has rank $d_0$, the columns of $\mathsf B_{\rm orth}=\mathsf B(\mathsf B\tp \mathsf B)^{-1/2}$ form an orthonormal basis of $\mathcal B$.

\begin{lemma}\label{steerlem}
For large $n$ and at every point of $\Pset$:
\begin{enumerate}
\item[\textup{(a)}] $\norm{\mathsf B}_{\rm op}\le C$ and $\sigma_{\min}(\mathsf B)\ge e^{-Cl_0\log n}$, where $\sigma_{\min}$ is the least singular value;
\item[\textup{(b)}] $\cJ$ has a right inverse of operator norm at most $\mu_R^{-(2s+6)}$.
\end{enumerate}
In particular, every real $X'\in\R^{d_0\times d}$ equals
$\dot{\mathcal X}[f]$ for some $f\in\mathcal H_R$ with $\norm f_{H^s}\le\mu_R^{-(2s+6)}\norm{X'}$.
\end{lemma}
\begin{proof}
\textit{Step 1.} We prove (a).
The matrix $\Om^{1/2}\Hs\tp K\Us\Om^{1/2}$ is real symmetric with operator norm $o(1)$, since
$K(I-\Vs K)^{-1}=(I-K\Vs)^{-1}K$, and
$\Zs\Om=\Om^{1/2}(I-\ii\,\Om^{1/2}\Hs\tp K\Us\Om^{1/2})^{-1}\Om^{1/2}$. Hence
\[
 \re(\Zs\Om)\ge \Om/2,\qquad
 \Us_0\tp\Qs_b=\Hs\tp\Hs_b^{\rm lo}
 =\left(\begin{smallmatrix}\operatorname{diag}(\alpha_l(b)/\alpha_l(R))\\0\end{smallmatrix}\right).
\]
Put $\mathsf B_0=\re(\Zs\Om)\Us_0\tp\Qs_b$. By the resolvent identity,
$\norm{\mathsf B-\mathsf B_0}_{\rm op}=O(\norm{h_R}_\infty)=O(\mu_R^{1-3\nu_0})$. The first $d_0$ rows of $\mathsf B_0$ give
$\sigma_{\min}(\mathsf B_0)\ge\tfrac12\min_{l\le l_0}\Om_l\min_{l\le l_0}(\alpha_l(b)/\alpha_l(R))$.
By the first estimate in \eqref{b:radial}, \eqref{b:omega} and \eqref{b:chain} this gives
$\sigma_{\min}(\mathsf B)\ge e^{-C(l_0+1)\log(l_0+2)}$. Also $\norm{\mathsf B}_{\rm op}\le C$ by \eqref{b:BTheta}.

\textit{Step 2.} We prove that $\bft=\bft_*+\Vs_{K_b}h_R\bft$ and that, with $E=n^Ce^{Cl_0}$ and $C$
sufficiently large, $\bft_*$ satisfies (i) of Lemma~\ref{lem:trace}, and $\Us_0\mathsf B_{\rm orth}$ and the
last $d_0$ columns of $\bft_*$ satisfy (ii).
The identity follows from $\Vs_{K_b}\Qs_b=\Vs\Hs_b^{\rm lo}$ by the resolvent identity, as $\mathsf M_*$ is a constant matrix.
At points $z$ within complex distance $t\le R/40$ of the outer shell,
$|\Us_0(z)|\le Cn^3e^{2nt/R}$ by Lemma~\ref{b:waves}(a),(b), since
$\Us_0-\Hs=\Vs K_b\Us_0$ and $\Vs\Hs_b^{\rm lo}$ are uniformly bounded
at these points by duality. By (a), $\mathsf B$ has full column rank. The rows of $\mathsf M_*,\mathsf B$ of degree $l$ have norm $O(\Om_l)$ because
$\Zs\Om=\Om(I+\ii\Hs\tp K\Us\Zs\Om)$.
As $2lt/R\le l/20$, summing
$Cn^2(2l+1)e^{l/20}\Om_l$ over $l$ gives $|\Us_0(z)\mathsf M_*|\le Cn^2$. The rows of $\mathsf B_{\rm orth}$ of degree $l$ have norm
at most $\min\{1,C\Om_l/\sigma_{\min}(\mathsf B)\}$. For $l\ge C'l_0$ with $C'$ large this is at most
$e^{-l\log(l+1)}$ for large $n$, by
\eqref{b:omega}, the bound $\sigma_{\min}(\mathsf B)\ge e^{-C(l_0+1)\log(l_0+2)}$ of Step~1 and $l_0\to\infty$.
Splitting the same sum at $C'l_0$ gives $|\Us_0(z)\mathsf B_{\rm orth}|\le E$.
These bounds prove the upper estimate in (i) on real points and
(ii) on fixed small charts for the last $d_0$ columns and for
$\Us_0\mathsf B_{\rm orth}$.

For the lower estimate in (i), let $a\in\R^d$, $a'\in\R^{d_0}$ and write
$\phi=\bft_*\left(\begin{smallmatrix}a\\a'\end{smallmatrix}\right)=\Us_0 a_*+\Vs\Hs_b^{\rm lo}a'$ with
$a_*=a+\mathsf M_*a'$.
By \eqref{b:addition}, $\phi-\Hs a_*$ is a series in the functions $y_l(k|x|)Y_{lm'}(\widehat x)$
outside $B_b$. For $l\le n$ put
$\eta_1(r)=j_l(kr)/j_l(kR)$ and $\eta_2(r)=y_l(kr)/y_l(kR)$.
Between the two radii of $\Sigma_R$ both lie in $[c,C]$, and the Wronskian
\cite[10.50.1]{DLMF} gives
\[
 |(\eta_1/\eta_2)'(r)|=(kr^2|j_l(kR)y_l(kR)|\eta_2(r)^2)^{-1}
 \ge c(2l+1)/R
\]
by the bounds for $j_l,y_l$ in Lemma~\ref{b:bessel}. Thus the $2\times2$ matrix of values of $\eta_1,\eta_2$ at the two radii has determinant of
modulus at least $cn^{-5}$. The coefficient of $\eta_1$ is
$j_l(kR)(a_*)_{lm'}/\alpha_l(R)$, so Parseval gives
$|a_*|\le Cn^5\norm\phi_{\Sigma_R}$. On $S_R$ the difference $\phi-\Us_0a_*=\Vs\Hs_b^{\rm lo}a'$ has the multipliers
$-k\alpha_l(b)y_l(kR(1-2/n))$, $l\le l_0$, of modulus at least
$c(b/R)^l(2l+3)^{-3/2}\ge e^{-C(l_0+1)}$ by Lemma~\ref{b:bessel}. As $a=a_*-\mathsf M_*a'$, this bounds $|a'|+|a|$
by $E\norm\phi_{\Sigma_R}$.

\textit{Step 3.} We prove (b) and the last assertion by showing that $\cJ\cJ^*\ge\mu_R^{4s+12}I$.
For a unit pair $(X',Z_0')$ in the target, $\cJ^*(X',Z_0')$ has density
$g(z)=\bft(z)\mathsf N\bft(z)\tp$ with
$\mathsf N=\left(\begin{smallmatrix} Z_0'&X'{}\tp/2\\ X'/2&0\end{smallmatrix}\right)$,
so $1/\sqrt2\le\norm{\mathsf N}\le1$. On the shell
$\Vs_{K_b}=\Vs+\Vs\Tv(K_b)\Vs$ is bounded on $L^\infty$ by
integrability and Lemma~\ref{b:waves}(b), which also makes the kernel $\mathsf v_b(z,z')$
of $\Vs\Tv(K_b)\Vs$ holomorphic in the collar. Expanding the identity for $\bft$ in Step~2 gives
\[
 g=\bft_*\mathsf N\bft_*{}\tp+
 2\bft_*\mathsf N(\Vs_{K_b}u_R\bft_*)\tp
 +O\big(n^C(\norm{h_R}_\infty^2+\norm v_\infty)\big).
\]
Indeed the Neumann tail is quadratic in $h_R$ and $\bft_*$ is polynomially
bounded on the real shell. We apply Lemma~\ref{lem:poles} with
$\mathfrak C(z,z')=2\bft_*(z)\mathsf N\bft_*(z')\tp$ and
$\mathfrak r=\mathfrak C\,\mathsf v_b$. The complex bounds in Step~2
give (ii) at radius $R/40$ and (i) by Cauchy estimates on balls of
radius $n^{-10}/2$. The error satisfies (iii) since $\norm{u_R}_\infty\le C\mu_R^{1-3\nu_0}$ and $R_v=\mu_R^2$.

If $\norm{\cJ^*(X',Z_0')}$ were at most $\mu_R^{2s+6}$, \eqref{pole} would
bound the local supremum $\epsilon$ in Lemma~\ref{lem:trace} by $\mu_R^{\nu_0/60}$.
Rotate the first $d$ columns of $\bft_*$ by an orthogonal completion of $\mathsf B_{\rm orth}$,
selecting $\Us_0\mathsf B_{\rm orth}$ and the last $d_0$ columns. The unselected
square block vanishes since $Z_0'\in\operatorname{ran}\Pi_{\mathcal B}$.
As $l_0=o(n)$, Lemma~\ref{lem:trace} applies and gives
$\epsilon\ge E^{-C_2\log n}/\sqrt2\ge e^{-C(l_0+\log n)\log n}=\exp(-o(p_R))$,
a contradiction by \eqref{b:chain}. Thus $\cJ\cJ^*\ge\mu_R^{4s+12}I$, and the
right inverse $\cJ^*(\cJ\cJ^*)^{-1}$ has norm at most $\mu_R^{-(2s+6)}$. If $\cJ f=(X',0)$, then $\mathsf B\tp\cJ_2 f=0$ and
$\dot{\mathcal X}[f]=X'$ by \eqref{steer}.
\end{proof}
\section{Compensation of the core by the inner shell}\label{sec:necessity}

To prove Lemma~\ref{prop:matrix}, we seek, in the variables $(\tau,v,w,Y)$ of Appendix~\ref{sec:setup}, a path $(\tau,v,w(\tau),0)$, $0\le\tau\le1$, along which both $w'(\tau)$
and the total derivative $\partial_\tau F+D_wF[w'(\tau)]$ are small.
We work at points where the volume $\cV$ of the columns of the weighted derivative matrix $\Ac$ in Section~\ref{ss:vol} is nearly maximal.
At such points, variations of the outer shell increase $\cV$ by at most a constant factor, which bounds $P(\ccf)$ in high angular degrees, and the inner shell then controls the remaining degrees.
These estimates then bound $\ccf\cdot\partial_\tau F$, and by duality we obtain $w'(\tau)$.
Finally, we show that a single choice of $v$ works along the whole path.

\subsection{A rank estimate for symmetrized products}\label{b:ss:rank}
We use the next lemma in Step~4 of the proof of Lemma~\ref{lem:decay}. Write $\sym T=(T+T\tp)/2$ for square $T$.
\begin{lemma}\label{lem:rank}
Let $\mathsf B_{\rm orth},\mathsf W\in\R^{d\times d_0}$ with $\mathsf B_{\rm orth}\tp \mathsf B_{\rm orth}=I$, and let
$\theta>0$. Let $n_\theta$ be the number of singular values of $\mathsf W$ greater than $\theta$, with multiplicity. If $n_\theta\ge d_0/2$,
there exists a subspace of $\mathrm{Sym}_{d_0}$ of dimension at least
$d_0^2/24$ such that $\norm{\sym(\mathsf W\Lambda \mathsf B_{\rm orth}\tp)}\ge \tfrac12\theta\norm\Lambda$ for every $\Lambda$ in it.
\end{lemma}

\begin{proof}
Take orthonormal singular pairs $\mathsf Wx_i=\sigma_i y_i$, $\sigma_i>\theta$, $1\le i\le n_\theta$,
and put $e_i=\mathsf B_{\rm orth} x_i$. For symmetric $\Lambda$ supported on the span of
the $x_i$, put $T=\mathsf W\Lambda \mathsf B_{\rm orth}\tp$. The norm $\Lambda\mapsto\norm T$ satisfies $\norm T\ge\theta\norm\Lambda$ since $\sigma_i>\theta$ and the $e_i$ are orthonormal. Normalizing the matrices $x_ix_i\tp$ and $x_ix_j\tp+x_jx_i\tp$, $i<j$, in this norm, we get an orthonormal basis with images $T$ equal to
$y_ie_i\tp$ and
$(\sigma_i y_i e_j\tp+\sigma_j y_j e_i\tp)/(\sigma_i^2+\sigma_j^2)^{1/2}$. Writing $a_i=e_i\tp y_i$, expanding $\tr(T^2)$ and omitting the squares $(e_j\tp y_i)^2$, $i\ne j$, gives
\[
 \sum_T\tr(T^2)\ge\sum_i a_i^2+\sum_{i<j}
 \frac{2\sigma_i\sigma_j a_i a_j}{\sigma_i^2+\sigma_j^2}
 =\tfrac12\sum_i a_i^2+\int_0^\infty
 \Big(\sum_i a_i\sigma_i e^{-\sigma_i^2 t}\Big)^2\dd t\ge0.
\]
Thus $2\norm{\sym T}^2=1+\tr(T^2)$ gives mean squared singular
value at least $1/2$ for symmetrization on the space of the images $T$. Since symmetrization is
contractive, at least a third of its $n_\theta(n_\theta+1)/2$ singular
values are $\ge1/2$. Take the inverse image of their right singular subspace under $\Lambda\mapsto T$. On this subspace, $\norm{\sym T}\ge\norm T/2\ge\theta\norm\Lambda/2$.
\end{proof}

\subsection{Decay of \texorpdfstring{$P(\ccf)$}{P(c)} in the angular degree}\label{ss:vol}
By \eqref{Y} and Lemma~\ref{b:trans}(i), $(D_YF)\tp\ccf$ determines $P(\ccf)$ up to
$O(e^{-\ctl n}\norm\ccf)$. We scale $(D_YF)\tp$ by $R_w$, which makes it negligible in \eqref{physical} by Lemma~\ref{lem:inner}.
To make the $2m$ columns of $\Ac$ below linearly independent for all $\Xi_j$, we add the block $\lambda I$ with $\lambda=e^{-\ctl n/4}$. Then $e^{-\ctl n}/\lambda$ is still exponentially small.
We identify $\mathcal H_b^*$ with $\mathcal H_b$ by the Riesz map, and let
$\mathfrak E=\mathcal H_b\oplus\mathrm{Sym}_d\oplus\R^{2m}$. At each real point
of $\Pset^{\C}$ in Lemma~\ref{b:analytic} define
$\Ac{}:\R^{2m}\to\mathfrak E$ and its volume by
\[
 \Ac{} {\ccf}=\bigl((D_w F)\tp {\ccf},\ R_w(D_Y F)\tp {\ccf},\ \lambda {\ccf}\bigr),
 \qquad \cV=\sqrt{\det(\Ac{}\tp\Ac{})}.
\]
Thus $\norm{\ccf}\le\lambda^{-1}\norm{\Ac\ccf}$, and $\cV$ is the norm of
the exterior product $\bom$ of the $2m$ columns of $\Ac$ in the
Hilbert space $\bigwedge^{2m}\mathfrak E$. For $\tau\in[0,1]$ put
\[
 \cV_*(\tau)=\sup_{\mathbb B_v\times\mathbb B_w\times\mathbb B_Y}
 \cV(\tau,\cdot)\ \ge\lambda^{2m}\ge e^{-Cn^5}.
\]
Where $\cV$ is nearly maximal, Lemma~\ref{lem:diff}(a) bounds the derivatives of $\bom$ by multiples of $\cV$. We therefore differentiate $\bom$ rather than
$(\Ac\tp\Ac)^{-1}$, for which we only have the bound $\lambda^{-2}$.

\begin{lemma}\label{lem:diff}
Fix $\tau\in[0,1]$, two points $\mathbf p_0,\mathbf p_1$ of
$\mathbb B_v\times\mathbb B_w\times\mathbb B_Y$ and $0<\eta\le1$, and
put $\mathbf p(\sigma)=\mathbf p_0+\sigma(\mathbf p_1-\mathbf p_0)$.
For large $n$, uniformly in these choices, the following holds on $0\le\sigma\le\eta$.
\begin{enumerate}
\item[\textup{(a)}] The exterior product $\bom$ of the columns of $\Ac$ satisfies
$\norm{\partial_\sigma^j\bom(\tau,\mathbf p(\sigma))}\le n^C\eta^{-j}\cV_*(\tau)$
for $j=1,2$.
\item[\textup{(b)}] Let $\mathbf e_1,\ldots,\mathbf e_{2m}$ be an orthonormal
family in $\mathfrak E$ and let $\fd$ be either
$\det[\Ac\tp\mathbf e_1,\ldots,\Ac\tp\mathbf e_{2m}]$ or this determinant
with one column replaced by $\partial_\tau F$ or by $D_YF[Y']$ for a
unit $Y'\in\mathrm{Sym}_d$. If $|\fd(\tau,\mathbf p(\sigma))|\le E$
for $0\le\sigma\le\eta$, where $E\ge e^{-n^8}$, then
$|\partial_\sigma\fd(\tau,\mathbf p(\sigma))|\le n^C\eta^{-1}E$.
\end{enumerate}
The constant $C$ does not depend on $\tau$, the points, $\eta$, the
family or $E$.
\end{lemma}
\begin{proof}
To approximate by polynomials on $[0,1]$, set $\sigma=\eta x$. As $R_v,R_w,R_Y\to0$, for large $n$ the disk
$|x-1/2|\le2$ maps into the domain of the derivative bounds of Lemma~\ref{b:analytic}.
Complexify the real Riesz maps linearly. Hadamard's
inequality bounds $\bom$ and $\fd$ on this disk by
$(Cn^3)^{2m}$, since $2m\le n^4$ and each scalar derivative is at most
$Cn$. On $[0,1]$ their Taylor polynomials at $1/2$ of degree $\lceil n^{10}\rceil$
therefore have error at most $e^{-n^9}$ through two derivatives by
Cauchy's estimates. This is smaller than $\cV_*(\tau)\ge e^{-Cn^5}$ and $E\ge e^{-n^8}$.
By Markov's polynomial inequality on $[0,1]$ each derivative multiplies bounds by at most twice the
squared degree, testing $\bom$ against unit vectors.
Since $\partial_\sigma=\eta^{-1}\partial_x$, this gives (a) and (b).
\end{proof}

For the proof of Lemma~\ref{lem:inner} we bound $P_{\ge l,\ge l}=(P_{ij})_{l_i,l_j\ge l}$.
The decay in $l$ comes from the rows of $\Ss$ in Lemma~\ref{b:trans}(i).
Let $Q=(I_{d_0}\ \,0)\in\R^{d_0\times d}$, so $Q\widetilde\Ss=\mathcal X$.
In the proof of the next lemma $\ccf$ varies with $v$. To eliminate its derivatives, let $\mathcal N\subset\mathrm{Sym}_{d_0}$ be the orthogonal complement of
the range of $\R^{2m}\ni\ccf'\mapsto X\re(\Zs\Xi(\ccf')\Zs\tp)X\tp$.
As $d_0\ge D_n^2\vp^2$, its codimension is at most
\begin{equation}\label{count}
2m\le 2D_n^4\le 2d_0^2/\vp^4=o(d_0^2).
\end{equation}
\begin{lemma}\label{lem:decay}
For large $n$, at every point of $\Pset$ with $\cV\ge\cV_*(\tau)/4$, for
every $\ccf\in\R^{2m}$ with $\norm{\Ac\ccf}=1$ and every integer $0\le l\le n$,
\begin{equation}\label{tail}
 \norm{P_{\ge l,\ge l}}\le \mu_R^{-C_s} R_w^{-1} e^{-2\ctl l},
\end{equation}
where $C_s$ depends only on $s$.
\end{lemma}
\begin{proof}
The proof has five steps. Steps~1 and~2 bound the derivatives of $\Ac\ccf$ and $P$ when $v$ varies, Steps~3 and~4 bound $\Cs X\tp\Lambda$ for one unit $\Lambda\in\mathcal N$, and Step~5 deduces \eqref{tail}.

\textit{Step 1.} For $f\in\mathcal H_R$ let $\Ac(\sigma),\bom(\sigma)$ be the values at $v+\sigma f$. We construct $\ccf(\sigma)\in\R^{2m}$, smooth
near $\sigma=0$, with $\ccf(0)=\ccf$, and prove
$\norm{(\Ac\ccf)^{(j)}(0)}\le n^CR_v^{-j}$ for $j=0,1,2$ when $\norm f=1$.
Take an orthonormal basis $\mathbf e_1=\Ac(0)\ccf,\mathbf e_2,\ldots,\mathbf e_{2m}$ of $\operatorname{ran}\Ac(0)$ oriented by
$\bom(0)$ and define
\[
 \av{\Ac(\sigma)\ccf(\sigma),u}
 =\frac{\av{\bom(\sigma),u\wedge\mathbf e_2\wedge\cdots\wedge\mathbf e_{2m}}}
 {\norm{\bom(0)}}\qquad(u\in\mathfrak E).
\]
Expanding the determinant on the right along the column containing $u$ gives such a vector $\ccf(\sigma)$, unique by
injectivity of $\Ac(\sigma)$. For unit $f$ apply
Lemma~\ref{lem:diff}(a) on the segments from $v$ to $0,\pm R_v f/2$, which lie in $\mathbb B_v$ even if $v$ is on its boundary.
The derivatives $\partial_0,\partial_\pm$ along them satisfy $\partial_+-\partial_-=R_v\partial_f$
and $\partial_+^2+\partial_-^2-2\partial_0^2=R_v^2\partial_f^2/2$, where $\partial_f$ is the derivative in $v$ along $f$. Since $\norm{\bom(0)}=\cV\ge\cV_*(\tau)/4$, this proves the claim.
The third and second components of $\Ac\ccf$ give $\lambda\norm{\ccf^{(j)}(0)}\le n^CR_v^{-j}$
and $R_w\norm{((D_YF)\tp\ccf)^{(j)}(0)}\le n^CR_v^{-j}$.

\textit{Step 2.} We prove that the matrix $P(\sigma)$ of $\ccf(\sigma)$ at $v+\sigma f$ satisfies
\begin{equation}\label{move}
 \norm{P^{(j)}(0)}\le n^C R_w^{-1} R_v^{-j}\norm f^j,\qquad j=0,1,2.
\end{equation}
Freeze $\Zs$ at $\sigma=0$ and put $\Cs(\sigma)=\Zs\Xi(\ccf(\sigma))\Zs\tp$.
By Lemma~\ref{b:steer}(a),
$P(\sigma)=\re(\widetilde\Ss(v+\sigma f)\Cs(\sigma)\widetilde\Ss(v+\sigma f)\tp)$.
In \eqref{Y}, $\mathsf L_b$ is fixed and equals $I+o(1)$ by Lemma~\ref{b:trans}(i), and the error derivatives
for unit $f$ are bounded by $e^{-\ctl n}\lambda^{-1}n^CR_v^{-2}=o(1)$
by Lemma~\ref{b:trans}(ii),(iv), so Step~1 and scaling give \eqref{move}.

\textit{Step 3.} For each unit $\Lambda\in\mathcal N$ we prove
\begin{equation}\label{two}
 \norm{\Cs_1X\tp\Lambda}+\norm{\sym(\Cs_2X\tp\Lambda \mathsf B\tp)}
 \le \mu_R^{-(2s+9)}R_w^{-1}.
\end{equation}
Dots denote $\sigma$-derivatives at $\sigma=0$.
We differentiate $QPQ\tp=\re(\mathcal X\Cs\mathcal X\tp)$. Since $\Zs$ is fixed and $\Lambda\in\mathcal N$, contraction with $\Lambda$ eliminates the term
containing $\dot\ccf$. By \eqref{steer},
\[
 \tfrac12\tr(\Lambda Q\dot P Q\tp)
 =\re\tr(\Lambda\dot{\mathcal X}[f]\Cs X\tp)
 =\av{\cJ f,(\Lambda X\Cs_1,-\sym(\Cs_2X\tp\Lambda \mathsf B\tp))},
\]
where the second test matrix has zero block on $\mathcal B^\perp$.
Thus \eqref{two} follows from \eqref{move} with $R_v=\mu_R^2$, the right inverse in
Lemma~\ref{steerlem}(b) and $n^C\le\mu_R^{-1}$, since $2+(2s+6)+1=2s+9$.

\textit{Step 4.} We find a unit $\Lambda\in\mathcal N$ with
\begin{equation}\label{both}
 \norm{\Cs X\tp\Lambda}\le\mu_R^{-(2s+10)}R_w^{-1}.
\end{equation}
Unlike \eqref{two}, this bounds the whole product with $\Cs_2$, and we need it for one $\Lambda$ only.
Put $\mathsf J=I-\mathsf p+\mathsf B(\mathsf B\tp\mathsf B)^{-3/2}\mathsf B\tp$, so that $\mathsf J\mathsf B=\mathsf B_{\rm orth}$.
By Lemma~\ref{steerlem}(a), $\norm{\mathsf J^{\pm1}}_{\rm op}\le e^{Cl_0\log n}$. Put $\mathsf W=\mathsf J\Cs_2X\tp$.
Since $\sym(\mathsf W\Lambda\mathsf B_{\rm orth}\tp)=\mathsf J\sym(\Cs_2X\tp\Lambda\mathsf B\tp)\mathsf J\tp$, \eqref{two} gives
$\norm{\sym(\mathsf W\Lambda \mathsf B_{\rm orth}\tp)}\le\theta/3$ for unit $\Lambda\in\mathcal N$,
where $\theta=3e^{Cl_0\log n}\mu_R^{-(2s+9)}R_w^{-1}$ for suitable $C$.
Fewer than $d_0/2$ singular values of $\mathsf W$ exceed $\theta$,
for otherwise, as $2m<d_0^2/24$ by \eqref{count}, the subspace in Lemma~\ref{lem:rank} would contain a unit
$\Lambda\in\mathcal N$ with $\norm{\sym(\mathsf W\Lambda\mathsf B_{\rm orth}\tp)}\ge\theta/2$, a contradiction. The symmetric matrices supported on the remaining right singular
subspace form a space of dimension at least $d_0^2/8>\operatorname{codim}\mathcal N$ and include a unit
$\Lambda\in\mathcal N$. Then $\norm{\mathsf W\Lambda}\le\theta$,
so \eqref{both} holds by \eqref{two} and \eqref{b:chain}.

\textit{Step 5.} For each real unit vector $a$ supported in degrees at least $l$ we prove
$|a\tp Pa|\le n^C\mu_R^{-(6s+22)}R_w^{-1}e^{-2\ctl l}$.
Let $\Lambda$ be as in Step~4, and let $u$ be a unit eigenvector of $\Lambda$ with
$|u\tp\Lambda u|\ge d_0^{-1/2}$. To isolate $a\tp Pa$, put $T=ua\tp$ and choose $f$ so that the derivative of $(Q-\sigma T)\widetilde\Ss(v+\sigma f)$ vanishes at $\sigma=0$. The last assertion of Lemma~\ref{steerlem}
with $X'=T\Ss$ and Lemma~\ref{b:trans}(i) give $f\in\mathcal H_R$ with
$\dot{\mathcal X}[f]=T\Ss$ and
$\norm f\le Cn^2\mu_R^{-(2s+6)}e^{-2\ctl l}$.
Put $Z\mv(\sigma)=(Q-\sigma T)\widetilde\Ss(v+\sigma f)$. Then $Z\mv(0)=X$,
$\dot Z\mv=0$ and $\norm{\ddot Z\mv}\le Cn(\norm f+\norm f^2)$
by Lemma~\ref{b:steer}(a). Differentiate
$(Q-\sigma T)P(\sigma)(Q-\sigma T)\tp=\re(Z\mv\Cs(\sigma)Z\mv\tp)$
twice and contract with $\Lambda$. The terms with $\dot\Cs$
contain $\dot Z\mv=0$, and $\tr(\Lambda\re(X\ddot\Cs X\tp))=0$ since $\Lambda\in\mathcal N$. Hence
\[
 2(u\tp\Lambda u)a\tp P a
 =2\re\tr(\ddot Z\mv\Cs X\tp\Lambda)
 +\tr\bigl(\Lambda(4T\dot P Q\tp-Q\ddot P Q\tp)\bigr).
\]
By \eqref{move} and \eqref{both} the right side is bounded by
$n^C\mu_R^{-(2s+10)}R_w^{-1}(\norm f+\norm f^2)$, which gives the claim since $(2s+10)+2(2s+6)=6s+22$.
Taking the supremum over $a$ and passing to the Frobenius norm gives
\eqref{tail}, and hence the lemma, with $C_s=6s+23$, since $n^C\sqrt d\le\mu_R^{-1}$.
\end{proof}

\subsection{A bound for \texorpdfstring{$P(\ccf)$}{P(c)}}\label{ss:inner}
As \eqref{tail} gives decay only when both degrees are large, we now also use the inner shell.
Fix $\tau\in[0,1]$ and put $\Us_*=(I-\Vs K_c(\tau))^{-1}\Hs_b$.
\begin{lemma}\label{lem:inner}
For large $n$, at any $(\tau,v,w,Y)\in\Pset$ with $\cV\ge\cV_*(\tau)/4$,
every $\ccf\in\R^{2m}$ satisfies
\begin{equation}\label{inner}
 \norm{P(\ccf)}\le \mu_RR_w^{-1}\norm{\Ac\ccf}.
\end{equation}
\end{lemma}
\begin{proof}
We argue by contradiction in four steps. Step~1 bounds a kernel formed from $P$ near the diagonal, Steps~2 and~3 its Fourier modes, and Step~4 the whole kernel.
Suppose $\norm{\Ac\ccf}=1$ and $\norm P>\mu_RR_w^{-1}$. Write
$\widetilde P=P/\norm P$ and
$\mathfrak K(z,z')=\Us_*(z)\widetilde P\Us_*(z')\tp$ for $z,z'\in B_b$.

\textit{Step 1.} We prove $|\mathfrak K(z,z')|\le e^{-c_1p_b}$ for $z,z'\in S_b$
with $|z-z'|\le\rn$, where $c_1=\nu_0/61$ is slightly below the exponent $\nu_0/60$ in \eqref{pole}.
Put $g(z)=\Us_b(z)\widetilde P\Us_b(z)\tp$. By Lemma~\ref{b:trans}(iii) and \eqref{b:chain},
$\norm g_{\mathcal H_b^*}\le (1+e^{-\ctl n}/\lambda)/\norm P
 \le 2R_w/\mu_R\le\mu_b^{2s+6}$.
The identity $\Us_*=\Hs_b+\Vs\Dc\Hs_b$ and Lemma~\ref{b:waves}(a),(b)
give $|\Us_*(z)|\le Cn^3e^{2n\varrho'/b}$ for $z$ within complex distance
$\varrho'\le b/40$ of the shell. The operator $\Vs_{K_c}=\Vs+\Vs\Dc\Vs$ is
bounded on $L^\infty(B_b)$ since $\Vs$ maps $L^2$ to $L^\infty$.
In $\Us_b=\Us_*+\Vs_{K_c}(K_b-K_c)\Us_b$, the multiplier $u_b$ has norm
$O(\mu_b^{1-3\nu_0})$ and the remaining perturbations have
$L^\infty$ operator norm at most $n^C(R_w+R_Y)$ by Lemma~\ref{b:waves}(a)
and Sobolev embedding. One Neumann expansion therefore gives
$\Us_b=\Us_*+\Vs_{K_c} u_b\Us_*+O(n^C\mu_b^{2-6\nu_0})$ on $B_b$.
We apply Lemma~\ref{lem:poles} with $g_0(z)=\mathfrak K(z,z)$ and
$\mathfrak C=2\mathfrak K$, where $\mathfrak r$ is $2\mathfrak K$ times the bounded
holomorphic kernel of $\Vs\Dc\Vs$
on the collar. The bound for $\Us_*$ and Cauchy's estimate give (i), (ii)
with $\varrho_1=b/40$.

Hence $|\mathfrak K(z,z')|\le\mu_b^{\nu_0/60}$ at inner net points $z'$
with $|z-z'|\le10\rn$. For $z,z'\in S_b$ with $|z-z'|\le\rn$,
apply \eqref{eq:grid} in the second variable on a normal square of side
$c\rn$ centered at $z'$, with degree $\lceil p_b/\log n\rceil\le n$.
The bound on the polydisk of radius $c/n$ is $n^C$, so
\[
 |\mathfrak K(z,z')|\le 2\mu_b^{\nu_0/60}
 +n^C(Cn^{-2})^{p_b/\log n}\le e^{-c_1p_b}.
\]

Use angular coordinates $\alpha,\alpha'$ on a great circle of
$S_b$ (any two points lie on one), write $\widehat\phi(\ell)=\int_0^{2\pi}\phi(\alpha)e^{-\ii\ell\alpha}\dd\alpha/(2\pi)$ for a row $\phi$ on it and $\ell\in\Z$, put
$\Kh(\ell,\ell')=\widehat\Us_*(\ell)\widetilde P\widehat\Us_*(\ell')\tp$,
and for each total frequency $j\in\Z$ and $u\in\R$ set
\[
 \Psi_j(u)=\int_0^{2\pi}\mathfrak K(\alpha+u,\alpha)e^{-\ii j\alpha}
 \frac{\dd\alpha}{2\pi}
 =\sum_\ell \Kh(\ell,j-\ell)e^{\ii\ell u}
 =\Psi_j^{(1)}(u)+e^{\ii ju}\Psi_j^{(2)}(u),
\]
where $\Psi_j^{(1)}$ takes the terms with $|\ell|\le |j-\ell|$ and $e^{\ii ju}\Psi_j^{(2)}$ the others, so that $\Psi_j^{(1)},\Psi_j^{(2)}$ contain only the smaller of the frequencies $|\ell|,|j-\ell|$.

\textit{Step 2.} We prove $\sup_\R|\Psi_j|\le e^{-ca_b}$ for $|j|\le j_*$.
The Fourier row $\widehat\Hs_b(\ell)$ has norm $O(n^3)$
and its entries of degree below $|\ell|$ vanish by restriction of spherical
harmonics. The correction $\Vs\Dc\Hs_b$ is bounded by $CJ^{-s}$
in a fixed strip $|\im\alpha|\le\varsigma$ by Lemma~\ref{b:waves}(b), so shifting the contour
$[0,2\pi]$ by $-\ii\varsigma\operatorname{sgn}\ell$ bounds its Fourier rows by $Ce^{-\varsigma|\ell|}$. In $\Kh(\ell,\ell')$
the modulus of $\widehat\Hs_b(\ell)\widetilde P\widehat\Hs_b(\ell')\tp$ is at most $Cn^6\norm{P_{\ge l,\ge l}}/\norm P$ with
$l=\min(|\ell|,|\ell'|)$ if $\max(|\ell|,|\ell'|)\le n$, and this product vanishes otherwise. We bound it by \eqref{tail} and $\norm P>\mu_RR_w^{-1}$. For the three terms containing the correction we
use $\norm{\widetilde P}=1$, the bound $O(n^3)$ for the regular rows and the
decay of the correction. If $\max(|\ell|,|\ell'|)>n$, a nonzero term has the
correction at a frequency of largest modulus, since the regular rows vanish
at frequencies above $n$. Thus, after enlarging $C_s$, for some $\eta\in(0,1/4)$ with
$4\eta<\min\{\varsigma,2\ctl\}$,
\[
 |\Kh(\ell,\ell')|\le E e^{-4\eta\min(|\ell|,|\ell'|)},\quad
 E=\mu_R^{-C_s},\quad
 |\Kh(\ell,\ell')|\le n^C e^{-4\eta\max(|\ell|,|\ell'|)}
 \ \text{ if }\max(|\ell|,|\ell'|)>n .
\]
The series for $\Psi_j$ converge absolutely.
Both $\Psi_j^{(1)},\Psi_j^{(2)}$ extend holomorphically to $|\im u|\le2\eta$ with modulus at most $CE$, as they contain only the smaller frequency,
and $|\Psi_j|\le e^{-c_1p_b}$ on $[-\rn,\rn]$ by Step~1, since $b<1$.

For $|j|\le j_*$ the strip bound is $CEe^{2\eta j_*}=e^{o(a_b)}$.
Lemma~\ref{b:lagrange} with $I_0=[-\rn,\rn]$, degree $a_b$, radius $2\eta$
and $r'=\eta/20$ gives
$\sup_{|u|\le r'}|\Psi_j|\le e^{-c_1p_b}(Cn^3)^{a_b}+e^{o(a_b)-2a_b}
\le e^{-a_b}$ by \eqref{b:chain}. By periodicity, Lemma~\ref{lem:prop} on
$[-\pi,\pi]$ with $I_0=[-\eta/20,\eta/20]$ and strip $|\im u|<\eta$ proves Step~2.

\textit{Step 3.} For $j_*<|j|\le2n$ we prove
$\sup_\R(|\Psi_j^{(1)}|+|\Psi_j^{(2)}|)\le e^{-cN}$.
Put $r=N/|j|=o(1)$ and suppress the second
group with $T=(1-D_u/j)^N$, $D_u=-\ii\partial_u$.
Since $Te^{\ii\ell u}=(1-\ell/j)^Ne^{\ii\ell u}$, this multiplier vanishes to order $N$ at the frequency $j$. We divide by it below only for $|\ell|\le N$.
By the strip bounds in Step~2, $|\Psi_j|\le CEe^2$ on the complex disk $|u|\le1/n$.
Apply Lemma~\ref{b:lagrange} from $[-\rn,\rn]$ to $|u|\le\rn$ with radius
$1/n$ and degree $\lceil p_b/\log n\rceil$.
The resulting bound is
$e^{-c_1p_b+o(p_b)}+CE(3n^{-2})^{p_b/\log n}\le e^{-c_1p_b/2}$.
Cauchy's estimate through order $2N$ loses a factor $e^{O(N\log n)}=e^{o(p_b)}$, since $N\log n\le\vp^{-3}p_b$,
so $|D_u^aT\Psi_j(0)|\le e^{-c_1p_b/3}$ for $a\le N$.
On the other hand, on the complex disk $|u|\le r$,
\[
 |T(e^{\ii ju}\Psi_j^{(2)})|=|e^{\ii ju}(-D_u/j)^N\Psi_j^{(2)}|\le CEe^N(r/\eta)^N
\]
by Cauchy's estimate with radius $\eta$. Thus the Taylor coefficients of
$T\Psi_j^{(1)}$ of orders $a\le N/2$ are bounded by
$e^{-c_1p_b/3}+CEe^N r^{N-a}\eta^{-N}\le e^{-2N}$,
since $\log E=C_sp_R=o(N)$ by \eqref{b:chain}.
On $|\im u|\le\eta$ we have
$|T\Psi_j^{(1)}|\le CE\sum_{a=0}^N (r/\eta)^a\le 2CE$
by the binomial expansion and Cauchy's estimate.
Hence on $[-\eta/2,\eta/2]$ the remaining Taylor tail is
$O(E2^{-N/2})$, and Lemma~\ref{lem:prop}, applied on $[-\pi,\pi]$
with $I_0=[-\eta/2,\eta/2]$, gives
$\sup_\R|T\Psi_j^{(1)}|\le e^{-cN}$.

For $|\ell|\le N$ the multiplier satisfies $|1-\ell/j|^N\ge(1-r)^N=e^{-o(N)}$.
Dividing the Fourier coefficients of $T\Psi_j^{(1)}$ with $|\ell|\le N$ by this multiplier
and bounding the terms of $\Psi_j^{(1)}$ with $|\ell|>N$ by $CEe^{-4\eta N}$ as in Step~2
gives $\sup_\R|\Psi_j^{(1)}|\le e^{-c'N}$. Applying the same argument to
$e^{-\ii ju}\Psi_j=\Psi_j^{(2)}+e^{-\ii ju}\Psi_j^{(1)}$ with $-j$ gives $\sup_\R|\Psi_j^{(2)}|\le e^{-c'N}$.

\textit{Step 4.} We derive $\sup_{S_b\times S_b}|\mathfrak K|=o(1)$ and contradict
the lower bound for its $L^2$ norm.
The terms with $|j|>2n$ sum absolutely on the real axis to
$O(n^Ce^{-2\eta n})$ by the second estimate for $\Kh$ in Step~2. The other
$O(n)$ terms tend to zero in sum by Steps~2 and~3 and \eqref{b:chain}. Since any two
points lie on a common great circle, the first claim follows.
But the map $a\mapsto\Us_*(b(1-2/n)\,\cdot) a$ into $L^2(S)$
has least singular value bounded below by $c>0$. Indeed the correction
has norm $O(J^{-s})$, while the regular columns are orthogonal with
norms at least $c\sqrt{2l+3}(1-2/n)^l$ by Lemma~\ref{b:bessel}.
Thus in unit sphere coordinates the $L^2(S\times S)$ norm of the
kernel is at least $c^2\norm{\widetilde P}=c^2$, a contradiction. This proves Lemma~\ref{lem:inner}.
\end{proof}
\subsection{Continuation along the core path}\label{ss:path}
\begin{lemma}\label{lem:comp}
There is $c'>0$ such that, for large $n$, all $\ccf\in\R^{2m}$ and all points of
$\Pset$ with $\cV\ge\cV_*(\tau)/4$,
\begin{equation}\label{dual}
 \norm{(D_Y F)\tp {\ccf}}\le C \mu_RR_w^{-1}\norm{\Ac{} {\ccf}},
 \qquad |{\ccf}\cdot\partial_\tau F|
 \le e^{-c'J}\norm{\Ac{} {\ccf}},
\end{equation}
and
\begin{equation}\label{physical}
 \norm{\Ac{} {\ccf}}\le 2\norm{((D_w F)\tp {\ccf},\lambda {\ccf})} .
\end{equation}
\end{lemma}
\begin{proof}
By \eqref{Y}, \eqref{inner}, Lemma~\ref{b:trans}(i) and $\norm\ccf\le\lambda^{-1}\norm{\Ac\ccf}$,
\[
 \norm{(D_YF)\tp\ccf}\le\norm{\mathsf L_b}_{\rm op}^2\norm P+e^{-\ctl n}\norm\ccf
 \le\bigl(4\mu_RR_w^{-1}+e^{-3\ctl n/4}\bigr)\norm{\Ac\ccf},
\]
which is the first estimate. Thus the component
$R_w(D_YF)\tp\ccf$ of $\Ac\ccf$ has norm at most $C\mu_R\norm{\Ac\ccf}$, and \eqref{physical} follows since $\mu_R\to0$.

For the second estimate in \eqref{dual}, Lemma~\ref{b:trans}(iii) gives
$|\ccf\cdot\partial_\tau F|\le\norm P\,\norm{\Us_b\tp(\partial_\tau K_c)\Us_b}
 +e^{-\ctl n}\norm\ccf$.
By the second identity in \eqref{b:Kdot},
$\Us_b\tp(\partial_\tau K_c)\Us_b=\Us_c\tp\dot\Dc\,\Us_c$, where
$\Us_c$ is the restriction to the core of $(I-\Vs K_c)\Us_b$. Adding
$\Vs(K_b-K_c)\Us_b$ to both sides of $(I-\Vs K_b)\Us_b=\Hs_b$ gives
\[
 \Us_c=\Hs_b+\Vs(u_b+w)\Us_b+\Vs\Hs_b\,Y\Hs_b\tp\Us_b
 \quad\text{on the core}.
\]
Split the source $(u_b+w)\Us_b+\Hs_bY\Hs_b\tp\Us_b$ at $|x|=b/2$. The exterior
part produces regular waves in $B_{b/2}$ with bounded column norms,
as does $\Hs_b$. Restriction to the core on orders $|m'|\ge J/2$
therefore gives a factor $C(2r_c/b)^{J/2}$ by the second estimate in \eqref{b:radial}. In the interior part only $\Hs_bY\Hs_b\tp\Us_b$ remains. Its high orders
already have a factor $C2^{-J/2}$ upon restriction to $B_{b/2}$, and $\Vs$
preserves order. Thus $\norm{(I-\Pi_<)\Us_c}_{\rm HS}\le n^Ce^{-cJ}$.
By \eqref{odd} at least one such factor occurs in every surviving
term, so $\norm{\Us_c\tp\dot\Dc\Us_c}\le n^Ce^{-cJ}$. With
\eqref{inner} we conclude that
\[
 |\ccf\cdot\partial_\tau F|\le\bigl(\mu_RR_w^{-1}n^Ce^{-cJ}+e^{-3\ctl n/4}\bigr)\norm{\Ac\ccf}
 \le e^{-c'J}\norm{\Ac\ccf},
\]
because $\log(1/R_w)=(2s+7)p_b=o(J)$ by \eqref{b:chain}.
\end{proof}

The next lemma gives points with one common $v$ at which Lemma~\ref{lem:comp} applies for all $\tau\in[0,1]$.
Put $r_J=e^{-c'J/2}$ with $c'$ as in Lemma~\ref{lem:comp}, so that $e^{-c'J}\ll r_J\ll R_w$.

\begin{lemma}\label{lem:cyl}
For large $n$
there exist $v\in\mathbb B_v$ and $\bar w\in\mathbb B_w$ such that
every $(\tau,v,w,0)$ with $0\le\tau\le1$ and
$\norm{w-\bar w}_{H^s}\le r_J$ belongs to $\Pset$ and satisfies
$\cV\ge\cV_*(\tau)/2$.
\end{lemma}
\begin{proof}
Put $\cV_{\max}=\sup_\tau\cV_*(\tau)$ and fix a point $(\tau_0,v,w_0,Y_0)\in\Pset$ with $\cV\ge0.99 \cV_{\max}$, where any factor in $(1/2,1)$ would do.
Choose at this point an oriented orthonormal frame $\mathbf e_j=(f_j,g_j,\zeta_j)$, $1\le j\le2m$,
of the range of $\Ac$, so that the determinant $\fd$ of the columns
$\Ac\tp\mathbf e_j$ equals $\cV$ at this point. Keep this frame fixed.
Everywhere $|\fd|\le\cV\le \cV_{\max}$, so it suffices to keep $\fd\ge\cV_{\max}/2\ge\cV_*(\tau)/2$.

To estimate derivatives of $\fd$, let $\partial_j$ be the derivative in $(w,Y)$ along
$(f_j,R_w g_j)$. For $\partial_*$ equal to $\partial_\tau$ or a
unit $Y$ derivative let $\fd_j$ be $\fd$ with column $j$ replaced by
$\partial_*F$. Since $\Ac\tp\mathbf e_j=\partial_j F+\lambda\zeta_j$, we have $\partial_*\fd=\sum_j\partial_j\fd_j$.
Indeed, for $i\ne j$ the determinant with $\partial_*F$ in column $i$ and $\partial_i\partial_jF$ in column $j$ cancels the one in which these two columns are interchanged.
Where $\fd\ge \cV_{\max}/4$ we have $\cV\ge|\fd|\ge\cV_*(\tau)/4$, so by \eqref{dual} and Riesz representation there is $\xi$ in the range of $\Ac$ with $\partial_*F=\Ac\tp\xi$
and $\norm\xi\le\kappa_*$,
where $\kappa_\tau=e^{-c'J}$ and $\kappa_Y=C\mu_R/R_w$.
Replacing $\mathbf e_j$ by $\xi$ in the frame and pairing its exterior product with $\bom$, we get $|\fd_j|\le\kappa_*\cV_{\max}$.

Consider a segment in $\mathbb B_v\times\mathbb B_w\times\mathbb B_Y$ starting at a point with $\fd\ge \cV_{\max}/2$. By Lemma~\ref{lem:diff}(b)
applied to $\fd$ on the full segment, $\fd\ge\cV_{\max}/4$ on its initial part $0\le\sigma\le n^{-C}$, where $\sigma$ is the parameter in that lemma. We apply the same estimate to $\fd_j$
on this part with $E=\kappa_*\cV_{\max}\ge e^{-n^8}$. For a unit direction $\nu$ of $w$ or $Y$, with $R_\nu=R_w$ or $R_Y$ respectively, take the two segments on which only this variable moves, to
$\pm R_\nu\nu/2$. Their directions differ by $R_\nu\nu$, so subtracting the derivatives along them gives
$|\partial_\nu\fd_j|\le n^CE/R_\nu$ and, likewise, $|\partial_\nu\fd|\le n^C\cV_{\max}/R_\nu$, even at the boundary. Since $R_Y=R_w^2$, we obtain
$|\partial_*\fd|\le n^CR_w^{-1}\kappa_*\cV_{\max}$ and $\norm{D_w\fd}\le n^C\cV_{\max}/R_w$.
Put $\bar w=(1-2r_J/R_w)w_0$. Starting from $(\tau_0,v,w_0,Y_0)$, set $Y$ to zero,
move $w_0$ to any $w$ in the ball $\norm{w-\bar w}_{H^s}\le r_J$, then vary $\tau$ to either endpoint.
This ball lies inside $\mathbb B_w$. As long as $\fd\ge\cV_{\max}/2$, the three moves decrease $\fd$ by at most
$n^C(\mu_R+3r_J/R_w+e^{-c'J}/R_w)\cV_{\max}=o(\cV_{\max})$ by \eqref{b:chain}, one term for each move, as
$R_Y\kappa_Y/R_w=C\mu_R$ for the first.
Thus $\fd$ stays above $\cV_{\max}/2$.
\end{proof}

\begin{proof}[Completion of the proof of Lemma~\ref{prop:matrix}]
To keep $F$ nearly constant, take $v,\bar w$ from Lemma~\ref{lem:cyl} and $Y=0$, and solve in
$\mathcal H_b$ the equation
\[
 w'(\tau)=-(D_w F)\tp\bigl(D_w F(D_w F)\tp+\lambda^2 I\bigr)^{-1}\partial_\tau F ,
 \qquad w(0)=\bar w,
\]
where $(D_wF)\tp:\R^{2m}\to\mathcal H_b$ and the right side is evaluated
at $(\tau,v,w(\tau),0)$. For fixed $n$ it is locally Lipschitz. Let
$\mathbf g$ solve $(D_wF(D_wF)\tp+\lambda^2 I)\mathbf g=\partial_\tau F$.
While $\norm{w-\bar w}\le r_J$, Lemmas~\ref{lem:comp} and~\ref{lem:cyl} give the second estimate in \eqref{dual} and \eqref{physical}, and testing the equation for $\mathbf g$ with
$\mathbf g$ gives
\[
 \norm{w'}^2+\lambda^2\norm{\mathbf g}^2
 =\mathbf g\cdot\partial_\tau F\le 2e^{-c'J}(\norm{w'}^2+\lambda^2\norm{\mathbf g}^2)^{1/2} .
\]
Thus $\norm{w'}\le 2e^{-c'J}$ and the total derivative
$\partial_\tau F+D_wF[w']=\lambda^2\mathbf g$
has norm at most $2\lambda e^{-c'J}$. Since $2e^{-c'J}<r_J$, the solution
stays in the ball of radius $r_J$ about $\bar w$. Its speed is bounded, so it exists up to $\tau=1$.
By Lemma~\ref{b:path}(b), at $\tau=0$ and $\tau=1$ the operator $K$ is multiplication by $q_-$ and $q_+$ respectively, where
$q_-=-h+u_b+w(0)+u_R+v$ and $q_+=h+u_b+w(1)+u_R+v$.
Both potentials are supported in
$\overline B_{R(1-1/n)}\subset B_R\subset K_*$. For large $n$
both belong to $\K$, since
$\norm h_{H^s}\le M/2$ and the $H^s$ norms of the shell terms tend to zero by Section~\ref{ss:core}.
Since $\norm h_\infty=O(J^{-s})$, Sobolev embedding on
the shell terms gives $\norm{q_\pm}_\infty=o(1)$.
Choose a smooth axisymmetric cutoff equal to one on the support
of $h$ and supported in the core, away from the axis. Its product with $q_+-q_-$ is $2h$. Multiplication by this fixed cutoff is bounded on $H^t$. The proof of
Lemma~\ref{lem:size}, with $J,\psi_c$ in place of $N,\psi$,
thus gives
$\norm{q_+-q_-}_{H^t}\ge c_t\norm{2h}_{H^t}\ge c'_t J^{t-s}$,
proving the separation in
\eqref{eq:matrix-goal}. Integrating in $\tau$, we get
$\norm{F(q_+)-F(q_-)}_2\le 2\lambda e^{-c'J}\le2e^{-\ctl n/4}$, which proves Lemma~\ref{prop:matrix}
with exponent independent of $\vp$.
\end{proof}

\begin{proof}[Proof of Lemma~\ref{lem:uniformshell}]
To absorb the constant $C$ in \eqref{eq:matrix-goal}, take $c$ half the decay exponent in Lemma~\ref{prop:matrix}, which does not depend on the sequence.
If the claim fails, for each integer $j\ge2$ choose a counterexample
with $\eta=j^{-8(s+1)}$ and $n=n_j$ strictly increasing.
Since $H_n\le\eta n$, the choice $\vp=j$ satisfies $\vp^8 H_n\le n$. Lemma~\ref{prop:matrix}
gives admissible potentials with the required upper
bounds and, for large $j$, $\norm{q_+-q_-}_{H^t}\ge c_t(j^7H_n)^{-(s-t)}>\eta H_n^{-(s-t)}$, a contradiction.
\end{proof}

\medskip
\noindent\textit{Formal verification.} The repository \cite{LeanRepo}
records Lean~4 formulations for the original results with fixed $U$
and assumes Borsuk--Ulam for the dimension bound. The uniformity in
$|U|$ and the revised proofs in this paper, including the common
sampling argument and the two-shell construction, are not claimed
to be verified by that formalization.

\medskip
\noindent\textit{Use of generative AI.} Generative AI tools were used in the preparation of this paper and of the formalization. The authors take full responsibility for its content.

\end{document}